\documentclass[11pt,reqno]{amsart}
\usepackage[letterpaper,top=1.04in,bottom=1.03in,left=1.15in,right=1.15in,headsep=15pt]{geometry}
\usepackage{amssymb,mathtools,microtype,enumitem,xcolor,mathrsfs,comment}
\colorlet{revision}{blue}
\newcommand{\rev}[1]{{\color{revision}#1}}
\usepackage[hidelinks,
 pdfauthor={Ionuț Chifan},
 pdftitle={Primeness for von Neumann algebras arising from negatively curved groups}]{hyperref}
\newtheorem{intro}{Theorem}

\newtheorem{introcor}[intro]{Corollary}
\newtheorem{thm}{Theorem}[section]
\newtheorem{lem}[thm]{Lemma}
\newtheorem{prop}[thm]{Proposition}
\theoremstyle{remark}
\newtheorem{rem}[thm]{Remark}

\newcommand{\II}{\mathrm{II}_1}
\newcommand{\NC}{\mathcal{NC}_1}

\newcommand{\ax}[1]{\mbox{\href{https://arxiv.org/abs/#1}{arXiv:#1}}}

\setlist[enumerate]{label=\textup{(\roman*)},topsep=3pt,itemsep=2pt,leftmargin=2em}
\numberwithin{equation}{section}
\allowdisplaybreaks[1]
\title[Quasi-cocycles and primeness]{Primeness for von Neumann algebras arising from negatively curved groups}
\author{Ionu\textcommabelow{t} Chifan}
\address{Department of Mathematics, University of Iowa, Iowa City, IA 52242, USA}
\email{ionut-chifan@uiowa.edu}
\date{}
\subjclass[2020]{Primary 46L36, 46L10. Secondary 20F67}
\keywords{Primeness, unique prime factorization, group von Neumann algebras, acylindrically hyperbolic groups, quasi-cocycles}
\thanks{The author was partially supported by NSF grants DMS-2154637 and DMS-2452247.}
\begin{document}
\begin{abstract}
We prove that the group von Neumann algebra $\mathrm L(G)$ of every
countable nonamenable exact group $G$ admitting an unbounded
quasi-cocycle into a mixing weakly-$\ell^2$ orthogonal representation
is prime, i.e., it cannot be decomposed as a tensor product of two
diffuse von Neumann algebras.
In fact, we establish the stronger infinite-index conjecture
from \cite{CKP} for all exact groups in this class, as well as
its analogue for group measure space von Neumann algebras
$L^\infty(X,\mu)\rtimes G$ arising from free ergodic probability
measure preserving actions $G\curvearrowright(X,\mu)$.
We also establish an asymptotic orthogonality result for
crossed products of finite amenable von Neumann algebras by
finite direct products of groups in this class. As a consequence,
we obtain unique prime factorization for finite tensor products
of the corresponding group factors when the groups are icc.
In particular, our results apply to all countable exact
acylindrically hyperbolic groups.
Our approach combines techniques from geometric group theory
developed in \cite{DGO,HO} and the spectral gap argument from
\cite{CS} with a new averaging technique over one tensor factor.
\end{abstract}
\maketitle

\section{Introduction}

A $\mathrm{II}_1$ factor $\mathcal M$ is called \emph{prime} if it
cannot be decomposed as a tensor product of two diffuse von Neumann
algebras. The first examples of prime $\mathrm{II}_1$ factors were
obtained by Popa in \cite{Po83}, who established primeness for the
von Neumann algebras of free groups on uncountably many generators.
The corresponding problem for free groups on countably many
generators remained open for some time and was subsequently
settled by Ge in \cite{Ge} using Voiculescu's free entropy techniques.

\smallskip

A major development in this direction came with Ozawa's
solidity theorem \cite{Oz}, which established that the von Neumann
algebra $\mathrm L(G)$ of every hyperbolic group $G$ is solid,
that is, for every diffuse von Neumann subalgebra $\mathcal A \subset {\rm L}(G)$ its relative commutant $\mathcal A'\cap {\rm L}(G)$ is amenable. In particular, since
every nonamenable solid factor is prime, this yielded primeness
for the von Neumann algebras of all non-elementary icc hyperbolic
groups.

\smallskip

In a particularly influential work \cite{Po07}, Popa discovered
a new proof of the solidity, and hence primeness, of the free
group factors by combining his free malleable deformations with
a novel spectral gap argument. This approach laid the foundations
for many subsequent developments in the structural theory of
von Neumann algebras. Using an approach based on the study of
closable derivations, Peterson established in \cite{Pe} the
primeness of $\mathrm L(G)$ for every finitely generated icc
group $G$ with positive first $\ell^2$-Betti number.

\smallskip

Popa's spectral gap argument was subsequently refined and
extended to a wide variety of settings by various authors
within the framework of his deformation/rigidity theory.
These developments led to considerable progress in the study
of primeness and tensor product decompositions of von Neumann
algebras arising from countable groups and their probability
measure preserving actions (see, for instance,
\cite{Po08,CH,CS,PV,DI,Hoff,CKP,CdSS,DHI,Dr,IM,Dr23,AACK,CTY}, just to enumerate a few).

\medskip 

Our paper is motivated by a conjecture formulated in
\cite{CKP} concerning the primeness of von Neumann algebras
associated with groups exhibiting certain forms of negative
curvature. This conjecture strengthens and generalizes a
question raised earlier in \cite[Question~1.2]{CSU}.
To recall its precise formulation, throughout the remainder
of the paper all groups will be assumed to be countable
and discrete. Following \cite[Definition~4.3]{CKP},
we say that a nonamenable group $G$ belongs to the class $\NC$
if it admits an unbounded quasi-cocycle
$q:G\rightarrow\mathcal H$ into a mixing, weakly-$\ell^2$
orthogonal representation
$\pi:G\rightarrow\mathcal O(\mathcal H)$.

\smallskip

One of the basic manifestations of negative curvature for groups
in the class $\NC$ is that any two commuting infinite subgroups
$H,K<G$ generate a subgroup $HK<G$ of infinite index
(see \cite{CS,CKP}). In particular, such groups cannot be
decomposed as direct products of two infinite groups.
It is therefore natural to investigate whether this phenomenon
can also be detected at the level of their von Neumann algebras.

\smallskip

In this direction, it was conjectured in
\cite[Conjecture~8.2]{CKP} that, for every group $G\in\NC$,
every nonzero projection $p\in\mathrm L(G)$ and every pair of
commuting diffuse von Neumann subalgebras
$\mathcal B,\mathcal C\subset p\mathrm L(G)p$ generate together a von Neumann subalgebra
$\mathcal B\vee\mathcal C\subset p\mathrm L(G)p$ of infinite
Pimsner--Popa index. Following \cite{AACK,CTY}, we refer to
this property of a tracial von Neumann algebra as
\emph{$s$-primeness}. Clearly, every $s$-prime
$\mathrm{II}_1$ factor is prime.

\smallskip 

The class $\NC$ encompasses a large variety of groups arising
naturally in geometric group theory and low-dimensional topology.
Besides groups with positive first $\ell^2$-Betti number, it
contains all acylindrically hyperbolic groups
\cite{DGO,HO,O,CKP}. In particular, this includes
non-elementary hyperbolic and relatively hyperbolic groups,
mapping class groups of surfaces of sufficiently high complexity,
outer automorphism groups of nonabelian free groups, and many
graph products of groups (see \cite[Examples~4.8]{CKP}).

\smallskip

Already prior to the formulation of the conjecture in \cite{CKP},
its conclusion for groups with positive first $\ell^2$-Betti
number could be deduced from the $L^2$-rigidity results
of Peterson \cite{Pe}.
Subsequently, the conjecture was established in
\cite[Theorem~A]{CKP} for groups belonging to the class
$\NC\cap\operatorname{Quot}(\mathcal C_{\mathrm{rss}})$,
which includes, among others, infinite central quotients of
pure surface braid groups and mapping class groups of surfaces
of low genus. More recently, the conjecture was confirmed for
non-elementary finitely generated groups hyperbolic relative
to a finite family of proper exact subgroups
\cite{AACK,CTY}.
Finally, using a different approach based on
filtrations, the author has recently established in
\cite[Corollary~D]{Ch} the primeness of the von Neumann
algebras of mapping class groups of closed orientable
surfaces of genus $g\geq 3$, as well as many of their icc
subgroups.

\medskip

In this paper we make further progress in this direction
by establishing \cite[Conjecture~8.2]{CKP} for all exact groups
in the class $\NC$. In fact, our result holds under the weaker
assumption of local reflexivity of the reduced group
$C^*$-algebra and also admits a natural counterpart for group
measure space von Neumann algebras.

\begin{intro}\label{A}
Let $G\in\NC$. Let $\mathcal A=\mathbb C$ or
$\mathcal A=L^\infty(X,\mu)$, where
$\sigma:G\curvearrowright(X,\mu)$ is a free ergodic probability
measure preserving action on a standard probability space.
Assume that the reduced crossed product
$\mathcal A\rtimes_{\sigma,r}G$ is locally reflexive.
Then the von Neumann algebra
$\mathcal M=\mathcal A\rtimes_\sigma G$ is $s$-prime.
\end{intro}

Notice that the local reflexivity assumption in
Theorem~\ref{A} is automatically satisfied whenever $G$ is
exact, since $\mathcal A$ is abelian and reduced crossed
products of exact $C^*$-algebras by exact groups are exact
\cite{BO}.

Since every acylindrically hyperbolic group belongs to the
class $\NC$, as an immediate consequence of
Theorem~\ref{A} we obtain the following result.

\begin{introcor}\label{B}
Let $G$ be an exact acylindrically hyperbolic group.
Then the following hold.
\begin{enumerate}
\item The group von Neumann algebra $\mathrm L(G)$ is $s$-prime.
In particular, if $G$ is icc, then $\mathrm L(G)$ is a prime
$\mathrm{II}_1$ factor.
\item For every free ergodic probability measure preserving
action $\sigma:G\curvearrowright(X,\mu)$, the group measure
space factor $L^\infty(X,\mu)\rtimes_\sigma G$ is $s$-prime
and hence prime.
\end{enumerate}
\end{introcor}

Among the examples covered by Corollary~\ref{B}, we would
like to single out the mapping class groups
$\operatorname{Mod}(S_g)$ of closed orientable surfaces of genus
$g\geq 3$ and the outer automorphism groups
$\operatorname{Out}(\mathbb F_n)$ of free groups of rank
$n\geq 3$. Indeed, these groups are icc \cite{BdH},
acylindrically hyperbolic \cite{DGO,O} and exact \cite{Ki,BGH}.
Thus, their group von Neumann algebras, as well as the group
measure space von Neumann algebras associated with all their
free ergodic probability measure preserving actions, are prime
$\mathrm{II}_1$ factors.

\smallskip

We emphasize that the von Neumann algebras of these groups
are far from being solid, as they contain commuting nonamenable
subalgebras. For instance, writing
$\mathbb F_n=H*\langle a\rangle$, where
$H=\mathbb F_{n-1}$, for every $h,k\in H$ let
$\alpha_{h,k}\in\operatorname{Aut}(\mathbb F_n)$ be the
automorphism fixing $H$ pointwise and sending $a$ to
$h^{-1}ak$. Since $H$ has trivial centralizer in $\mathbb F_n$,
the map $(h,k)\mapsto[\alpha_{h,k}]$ gives an embedding of
$H\times H$ into $\operatorname{Out}(\mathbb F_n)$.
Consequently, the relative commutant of a diffuse von Neumann
subalgebra of $\mathrm L(\operatorname{Out}(\mathbb F_n))$
can itself be nonamenable.

\smallskip

We now turn to a more precise structural result concerning the
position of commuting nonamenable subfactors, which constitutes
the main ingredient in the proof of Theorem~\ref{A}.

To motivate this result, let $G\in\NC$ and let
$q:G\rightarrow\mathcal H$ be an unbounded quasi-cocycle as
above. As observed in \cite[Lemma~4.7]{CKP}, whenever
$H,K<G$ are commuting nonamenable subgroups, the quasi-cocycle
$q$ is bounded on $HK$. In particular, if $(g_j)_j\subset G$
is any sequence satisfying
$\lim_{j\rightarrow\infty}\|q(g_j)\|=\infty$, then the
quasi-cocycle identity implies that $(g_j)_j$ eventually
leaves every two-sided translate of $HK$.

\smallskip

At the level of von Neumann algebras, this
translates into an asymptotic orthogonality property. Indeed,
since $\mathrm L(H)\vee\mathrm L(K)=\mathrm L(HK)$, for every
$s,t\in G$ we have
$\mathbb E_{\mathrm L(H)\vee\mathrm L(K)}
(u_su_{g_j}u_t)=0$ for all sufficiently large $j$.
By linearity and approximation, it follows that
\[
 \lim_{j\rightarrow\infty}
 \|\mathbb E_{\mathrm L(H)\vee\mathrm L(K)}
 (xu_{g_j}y)\|_2=0
 \quad\text{for all }x,y\in\mathrm L(G).
\]

One of the main contributions of the present paper is to show
that, for a suitable choice of the sequence $(g_j)_j$, this
asymptotic orthogonality phenomenon persists for arbitrary
commuting nonamenable subfactors, even in the more general
setting of group measure space von Neumann algebras.
Moreover, the sequence can be chosen independently of the
action and of the commuting subfactors under consideration.

In fact, we will establish a more general result for actions of
direct products of groups in the class $\NC$. 
For $G=G_1\times\cdots\times G_d$ and $1\leq i\leq d$, let
$\widehat G_i=\prod_{k\ne i}G_k$. .

\goodbreak
\begin{intro}\label{C}
\textup{(i)} Let $G\in\NC$. Then there exists a sequence $(g_j)_j\subset G$
tending to infinity with the following property.\par\nopagebreak

Let $\mathcal M=\mathcal A\rtimes_\sigma G$ be as in
Theorem~\ref{A}, let $p\in\mathcal M$ be a nonzero projection
and let $\mathcal P,\mathcal Q\subset p\mathcal Mp$ be
commuting nonamenable subfactors. Then, for every
$x,y\in\mathcal M$, we have
\begin{equation}\label{mainlimit}
 \lim_{j\rightarrow\infty}
 \|\mathbb E_{\mathcal P\vee\mathcal Q}
 (pxu_{g_j}yp)\|_2=0.
\end{equation}
Moreover, if $G$ is acylindrically hyperbolic, then one can
choose $g_j=a^j$ for every $j\in\mathbb N$, where $a\in G$
is an infinite order element.

\smallskip

\noindent\textup{(ii)} Let $G=G_1\times\cdots\times G_d$, where
$G_i\in\NC$ for every $1\leq i\leq d$. There is a sequence
$g_j=(g_{1,j},\ldots,g_{d,j})\in G$, with $g_{i,j}\to\infty$
for every $i$, satisfying the following property.

Let $\sigma:G\curvearrowright(\mathcal A,\tau)$ be a trace-preserving
action on a finite amenable von Neumann algebra with separable
predual and faithful normal tracial state, and let
$\mathcal M=\mathcal A\rtimes_\sigma G$. Assume that $G$ is exact
or that $\mathcal A\rtimes_{\sigma,r}G$ is locally reflexive.
Let $0\ne p\in\mathcal M$ be a projection and let
$\mathcal P,\mathcal Q\subset p\mathcal Mp$ be commuting von Neumann
subalgebras. If $\mathcal Q$ has no amenable direct summand and
\begin{equation}\label{prod:nonint}
 \mathcal P\nprec_{\mathcal M}\mathcal A\rtimes_\sigma\widehat G_i
 \qquad\text{for every }1\leq i\leq d,
\end{equation}
then \eqref{mainlimit} holds for every $x,y\in\mathcal M$.
Moreover, whenever $G_i$ is acylindrically hyperbolic, we can
choose $g_{i,j}=a_i^j$ for an infinite order element $a_i\in G_i$.

\noindent Here, $\prec_{\mathcal M}$ denotes Popa's intertwining
relation for von Neumann subalgebras of $\mathcal M$, \cite{Po}.
\end{intro}

In particular, by Popa's intertwining-by-bimodules criterion
\cite{Po}, Theorem~\ref{C} implies that
$\mathcal M\nprec_{\mathcal M}\mathcal P\vee\mathcal Q$.
In the case of acylindrically hyperbolic groups we obtain the
stronger conclusion that there exists an infinite cyclic
subgroup $\langle a\rangle<G$ such that
$\mathrm L(\langle a\rangle)\nprec_{\mathcal M}
\mathcal P\vee\mathcal Q$ for every such pair of commuting
nonamenable subfactors $\mathcal P,\mathcal Q$. The same
conclusion holds for the pairs in part \textup{(ii)} when all
the $G_i$ are acylindrically hyperbolic, with
$a=(a_1,\ldots,a_d)$.

Combining Theorem~\ref{C}\textup{(i)} with several known results concerning
finite index inclusions and central sequences, we derive
Theorem~\ref{A} in Section~\ref{index}.

Notice that for $d=1$ and $\mathcal A$ abelian, condition
\eqref{prod:nonint} holds for every diffuse factor $\mathcal P$. Thus
part \textup{(ii)} implies part \textup{(i)}. We prove the
two assertions together in Section~\ref{escape}, where we also
discuss the case when both algebras may have amenable direct
summands (see Proposition~\ref{prod:mixed}).

\medskip

We now turn to the problem of unique prime factorization.
In their pioneering work \cite{OP}, Ozawa and Popa established
a unique prime factorization theorem for tensor products of
group factors associated with nonamenable icc hyperbolic groups.
Combining Theorem~\ref{C}\textup{(ii)} with their intertwining
argument, we obtain the following result for all exact icc
groups in the class $\NC$.

\begin{intro}\label{D}
Let $G_1,\ldots,G_d\in\NC$ be exact icc groups and assume that
\[
 \mathcal M=\mathrm L(G_1)\bar\otimes\cdots\bar\otimes\mathrm L(G_d)
 =\mathcal N_1\bar\otimes\cdots\bar\otimes\mathcal N_m,
\]
where $\mathcal N_1,\ldots,\mathcal N_m$ are $\mathrm{II}_1$
factors. Then $m\leq d$. Moreover, there exist a partition
$\{1,\ldots,d\}=J_1\sqcup\cdots\sqcup J_m$ into nonempty sets,
scalars $t_1,\ldots,t_m>0$ with $t_1\cdots t_m=1$ and 
$u\in\mathscr U(\mathcal M)$ such that, after identifying
$\mathcal M$ with the tensor product of the corresponding
amplifications, we have
\[
 u\mathcal N_\ell u^*
 =\left(\bar\otimes_{i\in J_\ell}\mathrm L(G_i)\right)^{t_\ell}
 \qquad\text{for every }1\leq\ell\leq m.
\]
\end{intro}

In particular, if all $\mathcal N_\ell$ are prime, then $m=d$
and the two prime factorizations agree up to permutation,
amplification and unitary conjugacy. This applies to all finite
products of exact icc acylindrically hyperbolic groups.
We prove Theorem~\ref{D} in Section~\ref{upf}.

\subsection*{Some ideas behind the proofs}

The strategy underlying the proof of our main results goes back
to the work \cite{CS}, where a
spectral gap argument in combination with local reflexivity was
used to study the position of commuting subalgebras in von Neumann
algebras arising from negatively curved groups. These ideas were
further developed in the subsequent works  \cite{CSU,CKP}.
In particular, the latter work laid out a general strategy for
establishing primeness of von Neumann algebras associated with
groups in the class $\NC$.

\smallskip 

To briefly recall this approach, given two commuting nonamenable
factors $\mathcal P,\mathcal Q\subset p\mathcal Mp$, the spectral
gap argument from \cite{CS} ensures that the unit balls of both
$\mathcal P$ and $\mathcal Q$ are uniformly concentrated, in
Fourier expansion, on balls of finite radius associated with
the quasi-cocycle. The main difficulty is to exploit this
information to obtain a similar control on the von Neumann
algebra generated by $\mathcal P$ and $\mathcal Q$. In the case
of $1$-cocycles, the multiplicativity of the associated Gaussian
deformations allows one to address this problem by standard
averaging arguments. For general quasi-cocycles, however, the
lack of uniform bimodularity and of adequate averaging techniques
constituted a major obstacle to completing this strategy, as
already pointed out in \cite[discussion preceding
Conjecture~8.2]{CKP}.

\smallskip

The main contribution of this paper is to overcome this
difficulty by developing a new averaging technique over one of
the two tensor factors. To briefly explain the idea, given a
contraction $z\in\mathcal P\vee\mathcal Q$, we consider its
expansion with respect to an orthonormal basis of
$L^2(\mathcal Q,\tau_p)$. The corresponding coefficients in
$\mathcal P$ satisfy simultaneous row and column bounds
(see \eqref{rowbounds}) which, together with an elementary
averaging argument over signs, allow us to uniformly control
the sum of the squares of their Fourier tails
(see Lemma~\ref{rows}). Combining this observation with an averaging
argument over the unitary group of $\mathcal Q$ and a suitable
matrix approximation technique, we obtain a weaker form of
Fourier concentration for elements of $\mathcal P\vee\mathcal Q$
(see Lemma~\ref{finite}). More precisely, we show that the elements
$vzw$ are concentrated on finitely many right translates of a
quasi-cocycle ball, on average over finitely many
$v\in\mathscr U(\mathcal Q)$ and uniformly over all
$w\in\mathscr U(\mathcal P)$ (see \eqref{finiteavg}). A crucial
feature of this estimate is that the radius of the ball can be
chosen independently of $z$. On the other hand, we establish
new uniform multiplicity estimates for products of quasi-cocycle
balls along a suitable sequence of group elements $(g_j)_j$
(see Propositions~\ref{powers} and~\ref{one_sequence}). These estimates
allow us to control the $L^2$-norms of products of Fourier
truncations arising in the proof, while the errors incurred
in the corresponding scalar products can be estimated
independently of the multiplicity bounds (see Lemma~\ref{mult}).
Finally, combining these two ingredients with the intersection
estimates originating in \cite{CSU} (Lemma~\ref{overlap}), we
are able to exploit the freedom of varying $w$ in
$\mathscr U(\mathcal P)$ to establish the asymptotic
orthogonality result in Theorem~\ref{C} \textup{(i)},
from which Theorem~\ref{A} follows.

\smallskip

For direct products an additional difficulty arises already in
the case of two groups. Indeed, the spectral gap argument gives
uniform Fourier concentration of the unit ball of $\mathcal P$
on sets of the form
$(S_{1,R}\times G_2)\cup(G_1\times S_{2,R})$, where $S_{i,R}$
is a ball associated with the quasi-cocycle on $G_i$
(see Proposition~\ref{prod:gap}). On such a union the multiplicity
estimate fails. Here we use the full strength of
Lemma~\ref{finite}, which allows us to multiply $z$ on both
sides by contractions in $\mathcal P$. Using \eqref{prod:nonint},
we choose these contractions and truncate their Fourier expansions
in different ways. When both sets in the union are needed,
we retain on the left a nonzero amount of Fourier mass at
arbitrarily large quasi-cocycle length in the first coordinate.
Concentration on the union then allows us to restrict the second
coordinate to a ball. On the right we truncate only in the
second coordinate, which preserves
the row bound needed to apply the multiplicity estimate there
(see Lemmas~\ref{prod:select} and~\ref{prod:weights} and
\eqref{prod:row}).
This gives the desired vanishing first on a nonzero central
summand and then, by maximality, on the entire algebra.

Finally, if $\mathcal M=\mathcal P\bar\otimes\mathcal Q$ with
$\mathcal Q$ nonamenable, the conclusion of
Theorem~\ref{C}\textup{(ii)} is impossible. Hence $\mathcal P$
intertwines into a complementary crossed product. For group
factors, this is precisely the intertwining needed to apply
\cite[Proposition~12]{OP} and proceed by induction.

\subsection*{Use of AI}

The author used OpenAI's ChatGPT to help develop some of the proofs,
in particular the finite averaging argument in Lemma~\ref{finite},
the approximation and localization argument in
Lemma~\ref{prod:select}, and the estimates in the proof of
Theorem~\ref{C} that combine Lemmas~\ref{finite} and~\ref{mult}.
The author also used ChatGPT to assist in writing and revising
the manuscript.

\section{Products of quasi-cocycle balls}\label{geometry}

Let $G$ be a countable group, let $\pi:G\rightarrow\mathcal O(\mathcal H)$
be a mixing orthogonal representation and let $q:G\rightarrow\mathcal H$
be an unbounded quasi-cocycle for $\pi$. Hence there is $D\geq 0$ so that
\begin{equation}\label{defect}
 \|q(st)-q(s)-\pi(s)q(t)\|\leq D
 \qquad\text{for all }s,t\in G.
\end{equation}
We may assume that $q$ is anti-symmetric, that is,
$q(s^{-1})=-\pi(s^{-1})q(s)$ for every $s\in G$. Indeed, by
\eqref{defect} we have $\|q(s)+\pi(s)q(s^{-1})\|\leq\|q(e)\|+D$.
Thus replacing $q(s)$ by $\frac{1}{2}(q(s)-\pi(s)q(s^{-1}))$ gives
an anti-symmetric quasi-cocycle at bounded distance from $q$.
We still denote by $D$ a bound for its defect.
For every $s\in G$ and $R\geq 0$, let $|s|_q=\|q(s)\|$ and
$S_R=\{s\in G\,|\,|s|_q\leq R\}$, the $R$-radius balls with respect to $q$. Notice that $q(e)=0$ and
$S_R=S_R^{-1}$.

In the proof of Theorem~\ref{C} we will use two properties of the
sets $S_R$. The first concerns the intersections of left and right
translates of these sets and is a variant of the estimates obtained
in \cite[Proposition~2.1 and Corollary~2.2]{CSU}. The second is a uniform
multiplicity estimate. We will
construct a sequence $(g_j)_j$ with $|g_j|_q\rightarrow\infty$ such
that, for each fixed $R\geq 0$ and all sufficiently large $j$, the
number of ways of writing any $h\in G$ as $sg_jt$ with $s,t\in S_R$
is bounded by a constant depending only on $R$.

\begin{lem}\label{overlap}
Let $R,L\geq 0$ and let $g\in G$ satisfy $|g|_q>2R+L+3D$. Then,
for every $s\in S_R$ and $f\in G$, the set $sgS_R\cap S_Lf$ is finite.
Moreover, if $|g|_q>L+2R+4D$, then for every $h,f\in G$
and all but finitely many $t\in S_R$ the set
$\{s\in S_R\,|\,hsgt\in S_L f\}$ is finite.
\end{lem}

\begin{proof}
Suppose, towards a contradiction, that $sgS_R\cap S_Lf$ is infinite for some
$s\in S_R$ and $f\in G$. Then there exist sequences $(t_n)_n\subset S_R$
and $(y_n)_n\subset S_L$ such that the $y_n$ are pairwise distinct and
$sgt_n=y_nf$ for every $n\in\mathbb N$. Using \eqref{defect} for
the products $(sg)t_n$ and $y_nf$, we obtain
\begin{equation*}
 \|q(sg)-\pi(y_n)q(f)\|
 \leq\|q(y_n)-\pi(sg)q(t_n)\|+2D\leq L+R+2D.
\end{equation*}
Since $\pi$ is mixing and $y_n\rightarrow\infty$, we have
$\pi(y_n)q(f)\rightarrow 0$ weakly. Thus, by weak lower
semicontinuity of the norm, $|sg|_q\leq L+R+2D$. On the other hand,
\eqref{defect} gives $|sg|_q\geq |g|_q-|s|_q-D>L+R+2D$,
a contradiction.

For the second assertion, notice the first part of the
argument gives $|a|_q\leq L+R+2D$ whenever $aS_R\cap S_L b$ is
infinite, for arbitrary $a,b\in G$. If $hsgt\in S_L f$ for
infinitely many $s\in S_R$, taking inverses gives
$ft^{-1}g^{-1}s^{-1}\in S_L h$. Hence
$|gtf^{-1}|_q\leq L+R+2D$. Applying the same observation to
$gS_R\cap S_{L+R+2D}f$, we see that there are only finitely
many such $t$. \end{proof}

Notice that the lower bound on $|g|_q$ in Lemma~\ref{overlap} is
independent of both $s\in S_R$ and $f\in G$.

We next reduce the multiplicity estimate to an estimate on the
cardinality of $S_U\cap gS_Ug^{-1}$. Let $R\geq 0$, let $U=2R+D$
and fix $g,h\in G$. Suppose that $s_0gt_0=h$ for some $s_0,t_0\in S_R$.
If $s,t\in S_R$ are any other elements also satisfying $sgt=h$, then by \eqref{defect} and
anti-symmetry we have
\begin{equation}\label{fiberid}
 k=s_0^{-1}s\in S_U,\qquad \ell=t_0t^{-1}\in S_U
 \qquad\text{and}\qquad kg=g\ell.
\end{equation}
It follows from \eqref{fiberid} that $k\in S_U\cap gS_Ug^{-1}$. Since $k$ determines $s=s_0k$ and
hence $t=g^{-1}s^{-1}h$, it follows that
\begin{equation}\label{eq:fibercount}
 \sup_{h\in G}\#\{(s,t)\in S_R\times S_R\,|\,sgt=h\}
 \leq\#(S_U\cap gS_Ug^{-1}).
\end{equation}

For arbitrary $U\geq 0$ and $k\in S_U\cap gS_Ug^{-1}$, let
$\ell=g^{-1}kg\in S_U$. Applying \eqref{defect} to both sides of
$kg=g\ell$, we obtain
$\|q(k)+\pi(k)q(g)-q(g)-\pi(g)q(\ell)\|\leq 2D$.
In particular, we have
\begin{equation}\label{moving}
 \|\pi(k)q(g)-q(g)\|\leq 2U+2D,
 \qquad\text{for all }k\in S_U\cap gS_Ug^{-1}.
\end{equation}

\subsection{Powers in an acylindrically hyperbolic group}

\begin{prop}\label{powers}
Let $G$ be an acylindrically hyperbolic group. Then there exist an
element $a\in G$ of infinite order and an anti-symmetric quasi-cocycle
$q:G\rightarrow\ell^2_{\mathbb R}(G)$ for the left regular
representation such that $|a^j|_q=\sqrt j$ for every $j\geq 1$.
Moreover, letting $g_j=a^j$, for every $R\geq 0$ there exist
$j_R\in\mathbb N$ and $C_R\geq 1$ such that
\begin{equation}\label{multiplicity}
 \sup_{j\geq j_R}\sup_{h\in G}
 \#\{(s,t)\in S_R\times S_R\,|\,sg_jt=h\}\leq C_R.
\end{equation}
\end{prop}

\begin{proof}
By \cite[Theorem~1.2]{O} and \cite[Theorem~6.14(c)]{DGO}, $G$ admits
a hyperbolically embedded subgroup $H=\langle a\rangle\times K$,
where $a$ has infinite order and $K$ is finite. In fact, the argument
below applies to any hyperbolically embedded subgroup of this form.

Let $\lambda$ denote the left regular representation of $G$ on
$\ell^2_{\mathbb R}(G)$ and let
$\xi=|K|^{-1/2}\mathbf 1_K\in\ell^2_{\mathbb R}(H)$.
Consider the $1$-cocycle $c$ on $\langle a\rangle$ determined by
$c(a)=\xi$. Since $K$ commutes with $a$ and fixes $\xi$, it fixes
every $\lambda(a^i)\xi$, $i\in\mathbb Z$. Thus $c$ extends to a
$1$-cocycle on $H$ by letting $c(a^m b)=c(a^m)$ for every
$m\in\mathbb Z$ and $b\in K$. In particular, for every $j\geq 1$, we have 
\[
 c(a^j)=\sum_{i=0}^{j-1}\lambda(a^i)\xi.
\]
As the cosets $a^iK$, $i\in\mathbb Z$, are mutually disjoint, then
$\lambda(a^i)\xi$ are orthonormal. Using also the
anti-symmetry of $c$, we further get
\begin{equation}\label{segment}
 \|c(a^m b)\|^2=|m|,
 \qquad\text{for all }m\in\mathbb Z\text{ and }b\in K.
\end{equation}

Applying \cite[Theorem~1.4]{HO}
to the $H$-submodule $\ell^2_{\mathbb R}(H)\subset\ell^2_{\mathbb R}(G)$,
we get an anti-symmetric quasi-cocycle
$q:G\rightarrow\ell^2_{\mathbb R}(G)$ for $\lambda$ so that
$q|_H=c$. In particular, $|a^j|_q=\sqrt j$, for all $j\geq 1$.

Let $D$ be a defect bound for $q$. Fix $R\geq 0$, let $U=2R+D$ and pick $j_R\in\mathbb N$ with $2j_R>(2U+2D)^2$.
For every $k\notin H$, the supports of $q(a^j)$ and
$\lambda(k)q(a^j)$ are contained in the disjoint cosets $H$ and $kH$,
respectively. Hence, for every $j\geq j_R$, we have
\[
 \|\lambda(k)q(a^j)-q(a^j)\|^2=2j>(2U+2D)^2.
\]
From \eqref{moving} and \eqref{segment} it follows that
\[
 S_U\cap a^j S_U a^{-j}\subset S_U\cap H
 =\{a^m b\,|\,m\in\mathbb Z,\ |m|\leq U^2,\ b\in K\}.
\]
Thsi together with \eqref{eq:fibercount} yield \eqref{multiplicity} for 
$C_R=|K|(2\lfloor U^2\rfloor+1)$.
\end{proof}

Taking the free group of rank two in \cite[Theorem~6.14(c)]{DGO},
we also see that $G$ is nonamenable. Thus Proposition~\ref{powers}
recovers the fact that every acylindrically hyperbolic group belongs
to the class $\NC$.

\subsection{A sequence for an arbitrary mixing quasi-cocycle}

We now return to the general setting considered at the beginning of
this section. Notice that, by Lemma~\ref{overlap}, for every $U\geq 0$
and every $g\in G$ satisfying $|g|_q>3U+3D$, the set
$S_U\cap gS_Ug^{-1}$ is finite. Our next goal is to obtain a uniform
bound on the cardinalities of these intersections along a suitable
sequence of elements of $G$. To this end, we first establish the
following lemma.

\begin{lem}\label{prefix}
Assume that $S_T$ is infinite for some $T\geq 0$. Then, for every
$U\geq 0$, there exist a finite subset $K_U\subset G$, a constant
$M_U>0$ and a map $\rho_U:G\rightarrow G$ such that, for every $b\in G$,
letting $g=\rho_U(b)b$, we have
\begin{equation}\label{prefixest}
 |\rho_U(b)|_q\leq M_U
 \qquad\text{and}\qquad
 S_U\cap gS_Ug^{-1}\subset K_U.
\end{equation}
\end{lem}

\begin{proof}
Fix $U\geq 0$ and let $d=2U+2D$. Since $q$ is unbounded, we can
choose $a\in G$ such that $r=|a|_q$ satisfies
\begin{equation}\label{eq:boundbelow1}
 r>2T+U+3D
 \qquad\text{and}\qquad
 d+2(T+2D)+2<\frac{r}{2}.
\end{equation}
Let $\xi=q(a)/r$. Since $\pi$ is mixing, the set
$K_U=\{k\in G\,|\,\langle\pi(k)\xi,\xi\rangle>1/2\}$ is finite.

Fix $b\in G$. Again by mixing, the set
$F_b=\{t\in G\,|\,|\langle\pi(t)q(b),\xi\rangle|\geq 1\}$ is finite. Using the first inequality in \eqref{eq:boundbelow1} and Lemma~\ref{overlap} for $s=e$ we get that
$aS_T\cap S_Ut$ is finite for every $t\in F_b$. As $S_T$ is infinite,
we can choose $h\in S_T$ such that $ah\notin\bigcup_{t\in F_b}S_Ut$.
Since $S_U=S_U^{-1}$, this is equivalent to $kah\notin F_b$ for
every $k\in S_U$. Thus, we have
\begin{equation}\label{avoid}
 |\langle\pi(kah)q(b),\xi\rangle|<1
 \qquad\text{for every }k\in S_U.
\end{equation}

Let $\rho_U(b)=ah$ and $M_U=r+T+D$. Clearly, we have 
$|\rho_U(b)|_q\leq M_U$. Let $g=ahb$. Using formula \eqref{defect} twice,
we can write
\[
 q(g)=r\xi+\pi(ah)q(b)+\zeta,\qquad \|\zeta\|\leq T+2D.
\]
For every $k\in S_U\cap gS_Ug^{-1}$, using \eqref{moving} and
\eqref{avoid} for $k$ and $e$, we obtain
\begin{align*}
 r\big(1-\langle\pi(k)\xi,\xi\rangle\big)
 &\leq |\langle q(g)-\pi(k)q(g),\xi\rangle|
       +|\langle\pi(ah)q(b),\xi\rangle|+|\langle\pi(kah)q(b),\xi\rangle|
       \!+|\langle\zeta-\pi(k)\zeta,\xi\rangle|\\
 &\leq d+2+2(T+2D)<\frac{r}{2}.
\end{align*}
Hence $\langle\pi(k)\xi,\xi\rangle>1/2$, showing that $k\in K_U$.
\end{proof}

\begin{prop}\label{one_sequence}
Let $q:G\rightarrow\mathcal H$ be an unbounded anti-symmetric
quasi-cocycle into a mixing orthogonal representation $\pi$. Then one can find a sequence $(g_j)_j\subset G$ so that
$\lim_{j\rightarrow\infty}|g_j|_q=\infty$ and, for every $R\geq 0$,
there exist $j_R\in\mathbb N$ and $C_R\geq 1$ satisfying
\eqref{multiplicity}.
\end{prop}

\begin{proof}
If all $S_R$ are finite, any sequence with $|g_j|_q\rightarrow\infty$
satisfies \eqref{multiplicity} with $C_R=\#S_R$, as $s$ and $h$
determine $t$. Thus we may assume that some $S_T$ is infinite.

By \eqref{eq:fibercount}, it suffices to construct a sequence
$(g_j)_j$ with $|g_j|_q\rightarrow\infty$ such that
\begin{equation}\label{eq:uniformintersections}
 \sup_{j\geq i}\#(S_i\cap g_jS_i g_j^{-1})<\infty
 \qquad\text{for every }i\geq 1.
\end{equation}
We first pick the radii at which we will apply Lemma~\ref{prefix}.
Let $H_0=0$. For each $i\geq 1$, let
$U_i=i+2H_{i-1}+2D$, pick $K_{U_i}$, $M_{U_i}$ and $\rho_{U_i}$
as in Lemma~\ref{prefix}, and let $H_i=H_{i-1}+M_{U_i}+D$.
Here $H_i$ will bound the $q$-length of the product of the first $i$
factors in the construction of $g_j$, independently of $j\geq i$.

Fix $j\geq 1$ and pick $b_j\in G$ with $|b_j|_q>H_j+j+D$.
Let $y_{j+1}=b_j$ and, for $i=j,j-1,\ldots,1$, let
\[
 d_i=\rho_{U_i}(y_{i+1}),\qquad y_i=d_i y_{i+1}.
\]
Let $g_j=y_1=d_1\cdots d_j b_j$. Since $|d_i|_q\leq M_{U_i}$,
successive applications of \eqref{defect} give
$|d_1\cdots d_i|_q\leq H_i$ for every $1\leq i\leq j$. In particular, we have 
$|g_j|_q\geq |b_j|_q-H_j-D>j$.

To verify \eqref{eq:uniformintersections}, fix $i\geq 1$ and $j\geq i$.
Let $c=d_1\cdots d_{i-1}$, with $c=e$ if $i=1$. Then $g_j=cy_i$
and $|c|_q\leq H_{i-1}$. If $k\in S_i\cap g_jS_i g_j^{-1}$, let
$\ell=g_j^{-1}kg_j\in S_i$. We have
\[
 (c^{-1}kc)y_i=y_i\ell
 \qquad\text{and}\qquad
 |c^{-1}kc|_q\leq 2H_{i-1}+i+2D=U_i.
\]
Since $\ell\in S_{U_i}$ and $y_i=\rho_{U_i}(y_{i+1})y_{i+1}$,
it follows from \eqref{prefixest} that
$c^{-1}kc\in S_{U_i}\cap y_i S_{U_i}y_i^{-1}\subset K_{U_i}$.
Thus $S_i\cap g_jS_i g_j^{-1}\subset cK_{U_i}c^{-1}$. Although $c$
may depend on $j$, the cardinality of $cK_{U_i}c^{-1}$ is $\#K_{U_i}$,
which depends only on $i$. This proves \eqref{eq:uniformintersections}.

Finally, given $R\geq 0$, choose an integer $i\geq\max\{1,2R+D\}$.
Since $S_{2R+D}\subset S_i$, \eqref{eq:fibercount} yields
\eqref{multiplicity} with $j_R=i$ and $C_R=\#K_{U_i}$.
\end{proof}

\section{Fourier concentration of the unit balls of commuting subalgebras}\label{spectral}

Let $\sigma:G\curvearrowright (\mathcal A,\tau)$ be a trace-preserving action on aq finite amenable
von Neumann algebra with separable predual and faithful normal tracial state, and let $\mathcal M=\mathcal A\rtimes_\sigma G$. We still denote by $\tau$ the canonical trace on $\mathcal M$ extending the trace on $\mathcal A$. We denote by $\mathbb E_{\mathcal A}:\mathcal M\rightarrow\mathcal A$ the canonical $\tau$-preserving conditional expectation and by $(u_s)_{s\in G}$ the canonical unitaries implementing the action $\sigma$. For every $x\in\mathcal M$ and $s\in G$, we denote by $x_s=\mathbb E_{\mathcal A}(xu_s^*)\in\mathcal A$ the $s$-th Fourier coefficient of $x$. Thus every $x\in\mathcal M$ admits a Fourier expansion $x=\sum_{s\in G}x_su_s$, where the series converges in $\|\cdot\|_2$. Given a subset $E\subset G$, we denote by $\mathrm{P}_E$ the orthogonal projection from $L^2(\mathcal M)$ onto $\bigoplus_{s\in E}L^2(\mathcal A)u_s$. In particular, for every $x\in\mathcal M$, we have $\mathrm{P}_E(x)=\sum_{s\in E}x_su_s$ and $\|\mathrm{P}_E(x)\|_2^2=\sum_{s\in E}\|x_s\|_2^2$.

Throughout, we identify $\mathcal M$ with its canonical image in $L^2(\mathcal M)$ and take inner products to be linear in the first variable. Given a nonzero projection $p\in\mathcal M$, we denote by $\tau_p=\tau(p)^{-1}\tau|_{p\mathcal Mp}$ the normalized trace on $p\mathcal Mp$. Unless otherwise specified, all tracial norms are taken with respect to $\tau$. All von Neumann subalgebras $\mathcal P\subset p\mathcal Mp$ are understood to have unit $p$. We denote by $\mathscr Z(\mathcal P)$ the center of $\mathcal P$, by $\mathscr U(\mathcal P)$ the unitary group of $\mathcal P$, by $(\mathcal P)_1$ its operator norm unit ball and by $\mathbb E_{\mathcal P}:p\mathcal Mp\rightarrow\mathcal P$ the unique $\tau_p$-preserving conditional expectation.
\smallskip

Let $G=G_1\times\cdots\times G_d$ with $G_i\in\NC$. For each
$i$ let $q_i$ be an unbounded anti-symmetric quasi-cocycle into
a mixing weakly-$\ell^2$ orthogonal representation $\pi_i$ of $G_i$.
Let $D_i$ be a defect bound for $q_i$. For $s\in G_i$ let $|s|_i=\|q_i(s)\|$
and $S_{i,R}=\{s\in G_i\,|\,|s|_i\leq R\}$. Given a 
projection $0\neq p\in\mathcal M$ and a von Neumann subalgebra
$\mathcal P\subset p\mathcal M p$, for $J\subset\{1,\ldots,d\}$ and
$R\geq0$ let
\[
 W_{J,R}=\bigcup_{i\in J}\{s\in G\,|\,s_i\in S_{i,R}\}
 \quad\text{and}\quad
 \beta_J(R)=\sup_{w\in(\mathcal P)_1}\|(1-\mathrm{P}_{W_{J,R}})w\|_2.
\]
We use the convention $W_{\varnothing,R}=\varnothing$.

When $d=1$, the following result for an abelian core and a
locally reflexive reduced crossed product follows from the
spectral gap argument of \cite[proof of Theorem~3.2]{CS}
(see \cite[Theorem~4.2 and Proposition~4.1(3)]{AACK}).
We include the proof for products since we also allow a
noncommutative amenable core. This is the only place where
we use exactness/local reflexivity in the proof of
Theorem~\ref{C}.

\begin{prop}\label{prod:gap}
Let $\mathcal M=\mathcal A\rtimes_\sigma G$ be as above and suppose
that $G$ is exact or $\mathcal A\rtimes_{\sigma,r}G$ is locally
reflexive. Let $\mathcal P,\mathcal Q\subset p\mathcal M p$ be
commuting von Neumann subalgebras. If $\mathcal Q$ has no amenable
direct summand, then for $J=\{1,\ldots,d\}$ we have
\begin{equation}\label{prod:union}
 \lim_{R\to\infty}\beta_J(R)=0.
\end{equation}
\end{prop}

\begin{proof}
For the locally reflexive case, one can apply
\cite[Theorem~4.2 and Proposition~4.1(3)]{AACK} to the tensor
product of the arrays $q_i$ as in \cite[Proposition~1.4]{CS}
(see also \cite{CSU13} and \cite[(4.3)]{Ch}). Indeed, the ball of radius $R$ of
this array is contained in $W_{J,R+d-1}$ for $J=\{1,\ldots,d\}$.
Moreover, every nontrivial central summand of
$\mathcal P'\cap p\mathcal M p$ contains a nonzero normal image of
$\mathcal Q$ and hence is nonamenable.

Let $A=\mathcal A\rtimes_{\sigma,r}G$ and, after complexifying the
representations, let $\pi(s)=\otimes_{i=1}^d\pi_i(s_i)$ for
$s\in G$. Since each $\pi_i$ is weakly-$\ell^2$ and
$\lambda_G=\otimes_{i=1}^d\lambda_{G_i}$, we see that $\pi$
is weakly-$\ell^2$. Consider the $\mathcal M$-bimodule
$\mathcal K=L^2(\mathcal M)\otimes\mathcal H_\pi$ given by
\begin{equation*}
 (a u_h)(\zeta\otimes\eta)y
 =a u_h\zeta y\otimes\pi(h)\eta,\,
 \text{ for all } a\in\mathcal A,\ h\in G,\ y\in\mathcal M.
\end{equation*}
Since $\mathcal A$ is amenable, then \cite[Lemma~5.1 and its proof]{OP10b} implies that
this bimodule is weakly contained in the coarse $\mathcal M$-bimodule.
In particular, the representation of $A\odot A^{\mathrm{op}}$ on
$\mathcal K$ is continuous with respect to the minimal tensor norm.

For every $n\geq1$, consider the maps $\eta_n:G\to\mathcal H_\pi$ and
$V_n:L^2(\mathcal M)\to\mathcal K$ given by
\[
 \eta_n(s)=\otimes_{i=1}^d\frac{q_i(s_i)}{\max\{n,|s_i|_i\}}\,
 \text{ and } \, V_n(a u_s)=a u_s\otimes\eta_n(s),\text{ for all } s\in G, a\in\mathcal A.
\]
For every element 
$\zeta=\sum_{s\in G}\zeta_s u_s\in L^2(\mathcal M)$ we have that 
\[
 \|(1-\mathrm P_{W_{J,n}})\zeta\|_2^2
 \leq \|V_n(\zeta)\|^2
 =\sum_{s\in G}\|\zeta_s\|_2^2
   \prod_{i=1}^d\frac{|s_i|_i^2}{\max\{n,|s_i|_i\}^2}
 \leq\|\zeta\|_2^2.
\]
We now claim that for every $x,y\in A$ we have
\begin{equation}\label{prod:bimod}
 \lim_{n\to\infty}\sup_{\|\zeta\|_2\leq1}
 \|V_n(x\zeta y)-xV_n(\zeta)y\|=0.
\end{equation}
Indeed, first note the map $\eta\mapsto\eta/\max\{n,\|\eta\|\}$ is
$1/n$-Lipschitz. By \eqref{defect}, for $h,k,s\in G$
we have
$\|q_i(h_i s_i k_i)-\pi_i(h_i)q_i(s_i)\|
\leq |h_i|_i+|k_i|_i+2D_i$.
Thus, replacing one tensor factor at a time, we obtain
\[
 \|\eta_n(hsk)-\pi(h)\eta_n(s)\|
 \leq \frac{1}{n}\sum_{i=1}^d(|h_i|_i+|k_i|_i+2D_i)
 =\frac{C_{h,k}}{n}.
\]
Consequently, for $x=a u_h$ and $y=b u_k$, with $a,b\in\mathcal A$,
the orthogonality of the Fourier coefficients gives
\begin{align*}
 \|V_n(x\zeta y)-xV_n(\zeta)y\|^2
 &=\sum_{s\in G}\|a\sigma_h(\zeta_s)\sigma_{hs}(b)\|_2^2
       \|\eta_n(hsk)-\pi(h)\eta_n(s)\|^2\leq \frac{C_{h,k}^2}{n^2}
       \|a\|_\infty^2\|b\|_\infty^2\|\zeta\|_2^2.
\end{align*}
This, together with linearity, basic norm approximations, and contractivity of $V_n$ shows \eqref{prod:bimod}.
\smallskip

Now assume \eqref{prod:union} does not hold. Since $\beta_J$ is decreasing,
there are $\delta>0$ and $w_n\in(\mathcal P)_1$ such that
$\|V_n(w_n)\|\geq\|(1-\mathrm P_{W_{J,n}})w_n\|_2\geq\delta$
for every $n$. Let $\xi$ be the cyclic vector in the GNS
representation of a weak$^*$ cluster point of the positive
functionals on $A\otimes_{\min}A^{\mathrm{op}}$ given by
\[
 x\otimes y^{\mathrm{op}}\mapsto
 \langle xV_n(w_n)y,V_n(w_n)\rangle.
\]
In particular, $\|\xi\|\geq\delta$.

By \eqref{prod:bimod}, for every $x,y\in A$ and $c\in\mathcal Q$,
using $cw_n=w_nc$ and the fact that $V_n$ and $w_n$ are
contractions, we obtain
\begin{align*}
 \limsup_{n\to\infty}\|xV_n(w_n)-V_n(w_n)y\|
 &=\limsup_{n\to\infty}\|V_n(xw_n-w_ny)\|\leq\limsup_{n\to\infty}\|xw_n-w_ny\|_2\\
 &\leq\limsup_{n\to\infty}
 \big(\|(x-c)w_n\|_2+\|w_n(c-y)\|_2\big)\leq\|x-c\|_2+\|y-c\|_2.
\end{align*}
Passing to the limit along the corresponding subnet gives
\begin{equation}\label{prod:central}
 \|x\xi-\xi y\|\leq\|x-c\|_2+\|y-c\|_2.
\end{equation}

In particular, $\|x\xi\|\leq\|x\|_2$ and
$\|\xi y\|\leq\|y\|_2$. Hence the two actions extend to commuting
normal actions of $\mathcal M$. Indeed, one cand see that for $a,b\in A$ we have
$\|x(a\xi b)\|\leq\|b\|_\infty\|xa\|_2
\leq\|a\|_\infty\|b\|_\infty\|x\|_2$, and similarly on the
right. The assertion follows by the density of the linear span
of $A\xi A$ and Kaplansky's density theorem.
Approximating $c$ in $\|\cdot\|_2$ by elements of $A$ in
\eqref{prod:central} gives $c\xi=\xi c$. Moreover, since
$pw_n=w_np=w_n$, we have
$\|(1-x)\xi\|\leq\|p-x\|_2$ and
$\|\xi(1-x)\|\leq\|p-x\|_2$ for $x\in A$, by the same argument.
Thus $p\xi p=\xi$.
\smallskip 

We next verify that the resulting representation of
$\mathcal M\odot\mathcal M^{\mathrm{op}}$ is continuous with
respect to the minimal tensor norm. We use the observation in
\cite[Section~5.1, preceding Lemma~5.1.1]{Is} twice, extending
first to $A\odot\mathcal M^{\mathrm{op}}$ and then to
$\mathcal M\odot\mathcal M^{\mathrm{op}}$.
Indeed, if $A$ is locally reflexive, so is $A^{\mathrm{op}}$.
Viewing $\mathcal M^{\mathrm{op}}$ as a central summand of
$(A^{\mathrm{op}})^{**}$, we can approximate the inclusion of any
finite-dimensional operator subspace of $\mathcal M^{\mathrm{op}}$
pointwise weak$^*$ by completely contractive maps into
$A^{\mathrm{op}}$. By normality of the right action and weak
lower semicontinuity of the operator norm, the minimal tensor
norm bound passes to $A\odot\mathcal M^{\mathrm{op}}$.
Repeating the argument in the first variable gives the assertion.

\smallskip 

Suppose now that $G$ is exact. Since $\mathcal A$ is amenable
and has separable predual, \cite[Proposition~4.1.7]{Is} gives
weak exactness of $A$ in $\mathcal M$ and of $\mathcal M$ itself.
Thus \cite[Theorem~3.1.3\textup{(1)(ii)}]{Is} gives continuity
on $A\odot(A^{\mathrm{op}})^{**}$. By normality of the right
action, restricting the second variable to the central summand
$\mathcal M^{\mathrm{op}}$ of $(A^{\mathrm{op}})^{**}$ gives
the first extension. Interchanging the variables and using
weak exactness of $\mathcal M^{\mathrm{op}}$ gives continuity
on $A^{**}\odot\mathcal M^{\mathrm{op}}$. Restricting the first
variable to $\mathcal M$ gives the second extension.
\smallskip 

Finally, since $p\xi p=\xi\ne0$ and $\xi$ commutes with
$\mathcal Q$, the functional $\varphi(c)=\langle c\xi,\xi\rangle$
is a nonzero normal trace on $\mathcal Q$. Let $z\in\mathscr Z(\mathcal Q)$
be its support. The map $c\mapsto c\xi$ identifies
$L^2(\mathcal Qz,\varphi)$ with $\overline{\mathcal Q\xi}$
as $\mathcal Qz$-bimodules, since $a(c\xi)b=acb\xi$ for all
$a,b,c\in\mathcal Qz$. Thus the representation of
$\mathcal Qz\odot(\mathcal Qz)^{\mathrm{op}}$ by left and right
multiplication on $L^2(\mathcal Qz,\varphi)$ is continuous for
the minimal tensor norm. Applying \cite[Theorem~6.2.7]{BO} to the faithful normal tracial
state $\varphi(z)^{-1}\varphi|_{\mathcal Qz}$, we conclude that
$\mathcal Qz$ is amenable, contradicting our assumption on
$\mathcal Q$.
\end{proof}

\section{An averaging technique over a tensor factor}\label{average}

We retain the notation from Section~\ref{spectral}. The purpose of this section is to show that, given two commuting von Neumann subalgebras $\mathcal P,\mathcal Q\subset p\mathcal Mp$ with $\mathscr Z(\mathcal Q)\subset\mathcal P$, the uniform Fourier concentration of the unit ball of $\mathcal P$ can be used to obtain a suitable Fourier concentration estimate for elements of the unit ball of $\mathcal P\vee\mathcal Q$ after averaging over finitely many unitaries in $\mathcal Q$. For an increasing family $(S_R)_{R\geq0}$ of subsets of $G$ and $R\geq0$, we denote by
\begin{equation}\label{tail}
 \beta_{\mathcal P}(R)
 =\sup_{x\in(\mathcal P)_1}\|(1-\mathrm{P}_{S_R})x\|_2.
\end{equation}
We will apply the results of this section with $S_R=W_{J,R}$.

To explain the difficulty in passing from $\mathcal P$ to $\mathcal P\vee\mathcal Q$, assume first that $\mathcal Q$ is a factor. Let $z\in\mathcal P\vee\mathcal Q$ be a contraction and write $z=\sum_i a_ib_i$, where $(b_i)_i\subset\mathcal Q$ is an orthonormal basis of $L^2(\mathcal Q,\tau_p)$ and $a_i\in\mathcal P$. Applying the Fourier concentration estimate to each of the coefficients $a_i$ individually yields an estimate that depends on the number of terms in the expansion. However, as we will see in the proof of Lemma~\ref{finite}, the coefficients $a_i$ satisfy both $\sum_i a_i^*a_i\leq p$ and $\sum_i a_ia_i^*\leq p$. Our first observation is that, under these additional assumptions,
an elementary averaging argument over signs, in the spirit of the
noncommutative Khintchine inequalities, allows us to obtain a
uniform estimate for the sum of the squares of the Fourier tails
of the elements $a_i$.

\begin{lem}\label{rows}
Let $0\neq p\in\mathcal M$ be a projection and let $\mathcal P\subset p\mathcal Mp$ be a von Neumann subalgebra satisfying $\lim_{L\rightarrow\infty}\beta_{\mathcal P}(L)=0$. Then, for every $\eta>0$, there exists $L>0$ such that
\begin{equation}\label{squares}
 \sum_{i=1}^m\|(1-\mathrm{P}_{S_L})a_i\|_2^2\leq\eta^2
\end{equation}
for every $m\in\mathbb N$ and every $a_1,\ldots,a_m\in\mathcal P$ satisfying $\sum_{i=1}^m a_i^*a_i\leq p$ and $\sum_{i=1}^m a_ia_i^*\leq p$.
\end{lem}

\begin{proof}
Let $\Omega_m=\{-1,1\}^m$ and, for every
$\epsilon=(\epsilon_1,\ldots,\epsilon_m)\in\Omega_m$, let
$x_\epsilon=\sum_{i=1}^m\epsilon_i a_i\in\mathcal P$.
Observe that whenever a product of the signs $\epsilon_i$
contains a sign occurring an odd number of times, its average
over $\Omega_m$ is zero. Indeed, changing the sign of the
corresponding coordinate pairs each term in the sum with its
negative. In particular, for every $L>0$ we have
\begin{equation}\label{signs}
 \frac{1}{2^m}\sum_{\epsilon\in\Omega_m}
 \|(1-\mathrm{P}_{S_L})x_\epsilon\|_2^2
 =
 \sum_{i=1}^m\|(1-\mathrm{P}_{S_L})a_i\|_2^2.
\end{equation}

Since the operator norms of the $x_\epsilon$ need not be
uniformly bounded independently of $m$, we cannot directly
apply the concentration estimate \eqref{tail}. However, we
claim that the fourth powers of their $L^4$-norms are uniformly
bounded on average.

Indeed, for every $\epsilon\in\Omega_m$ we have
\[
 x_\epsilon^*x_\epsilon
 =\sum_{i=1}^m a_i^*a_i
 +\sum_{1\leq i<j\leq m}
 \epsilon_i\epsilon_j(a_i^*a_j+a_j^*a_i).
\]
Thus, using the preceding cancellation property of the signs
and the assumptions on the $a_i$, we obtain
\begin{align*}
 \frac{1}{2^m}\sum_{\epsilon\in\Omega_m}
 \|x_\epsilon\|_4^4
 &=\frac{1}{2^m}\sum_{\epsilon\in\Omega_m}
 \|x_\epsilon^*x_\epsilon\|_2^2=\left\|\sum_{i=1}^m a_i^*a_i\right\|_2^2
 +\sum_{1\leq i<j\leq m}
 \|a_i^*a_j+a_j^*a_i\|_2^2\\
 &\leq\tau(p)+2\sum_{i,j=1}^m\|a_i^*a_j\|_2^2=\tau(p)+2\tau\left(
 \left(\sum_{i=1}^m a_ia_i^*\right)^2\right)\\
 &\leq 3\tau(p)\leq 3.
\end{align*}
Here the last equality follows from the traciality of $\tau$.

Next, given $K>0$, for every $\epsilon\in\Omega_m$ let
$y_\epsilon=x_\epsilon\mathbf 1_{[0,K]}(|x_\epsilon|)
\in\mathcal P$. Clearly, $\|y_\epsilon\|_\infty\leq K$ and,
by functional calculus, we have
$\|x_\epsilon-y_\epsilon\|_2^2
\leq K^{-2}\|x_\epsilon\|_4^4$.
Thus, the preceding estimate yields
\[
 \frac{1}{2^m}\sum_{\epsilon\in\Omega_m}
 \|x_\epsilon-y_\epsilon\|_2^2
 \leq\frac{1}{2^mK^2}\sum_{\epsilon\in\Omega_m}
 \|x_\epsilon\|_4^4
 \leq\frac{3}{K^2}.
\]
On the other hand, since $K^{-1}y_\epsilon\in(\mathcal P)_1$,
it follows from \eqref{tail} that
$\|(1-\mathrm{P}_{S_L})y_\epsilon\|_2
\leq K\beta_{\mathcal P}(L)$ for every $\epsilon\in\Omega_m$.

Combining these estimates with \eqref{signs} and using the
triangle inequality, we obtain
\begin{align*}
 \left(\sum_{i=1}^m
 \|(1-\mathrm{P}_{S_L})a_i\|_2^2\right)^{1/2} &=\left(\frac{1}{2^m}\sum_{\epsilon\in\Omega_m}
 \|(1-\mathrm{P}_{S_L})x_\epsilon\|_2^2\right)^{1/2}\\
 &\quad\leq\left(\frac{1}{2^m}\sum_{\epsilon\in\Omega_m}
 \|x_\epsilon-y_\epsilon\|_2^2\right)^{1/2}
 +\left(\frac{1}{2^m}\sum_{\epsilon\in\Omega_m}
 \|(1-\mathrm{P}_{S_L})y_\epsilon\|_2^2\right)^{1/2}\\
 &\quad\leq\frac{\sqrt{3}}{K}+K\beta_{\mathcal P}(L).
\end{align*}
Finally, choosing $K>0$ sufficiently large so that
$\sqrt{3}/K<\eta/2$ and then $L>0$ sufficiently large so that
$K\beta_{\mathcal P}(L)<\eta/2$, we obtain \eqref{squares}.
Notice that both choices are independent of $m$ and of the
family $a_1,\ldots,a_m$, as desired.
\end{proof}

We now turn to the main result of this section. Before proceeding, we introduce some notation that will be used throughout the proof. For every $m\in\mathbb N$, we endow ${\mathbb M}_m(\mathcal M)$ with the trace $\mathrm{Tr}_m\otimes\tau$, where $\mathrm{Tr}_m$ denotes the unnormalized trace on ${\mathbb M}_m(\mathbb C)$. Thus, for every rectangular matrix $V=(V_{ij})_{i,j}\in {\mathbb M}_{m,n}(\mathcal M)$, we have $\|V\|_2^2=\sum_{i,j}\|V_{ij}\|_2^2$. In particular, given a row matrix $R\in {\mathbb M}_{1,m}(\mathcal M)$ and a matrix $V\in {\mathbb M}_{m,n}(\mathcal M)$, we have
\begin{equation}\label{rowops}
 \|RV\|_2\leq\|R\|_\infty\|V\|_2
 \quad\text{and}\quad
 \|RV\|_2\leq\|R\|_2\|V\|_\infty.
\end{equation}
Notice that the second inequality in \eqref{rowops} continues to hold, by density, for every row matrix $R$ with entries in $L^2(\mathcal M)$.

\begin{lem}\label{finite}
Let $0\neq p\in\mathcal M$ be a projection, let $\mathcal P,\mathcal Q\subset p\mathcal Mp$ be commuting von Neumann subalgebras with $\mathscr Z(\mathcal Q)\subset\mathcal P$ and let $\mathcal N=\mathcal P\vee\mathcal Q$. Assume that $\lim_{L\rightarrow\infty}\beta_{\mathcal P}(L)=0$. Then, for every $\eta>0$, there exists $L>0$ such that for every $z\in(\mathcal N)_1$ one can find a finite subset $F\subset G$, unitaries $v_1,\ldots,v_r\in\mathscr U(\mathcal Q)$ and scalars $\theta_1,\ldots,\theta_r>0$ satisfying $\sum_{\ell=1}^r\theta_\ell=1$ such that
\begin{equation}\label{finiteavg}
 \sup_{w,w^\prime\in(\mathcal P)_1}
 \sum_{\ell=1}^r\theta_\ell
 \|(1-\mathrm{P}_{S_LF})(v_\ell wz w^\prime)\|_2^2<\eta^2.
\end{equation}
\end{lem}
\begin{proof}
Fix $\eta>0$ and let $L>0$ be given by Lemma~\ref{rows} applied to $\eta/8$ in place of $\eta$. Fix $z\in(\mathcal N)_1$. We emphasize that all subsequent choices may depend on $z$, while $L$ has already been chosen independently of $z$.

Let $\mathcal Z=\mathscr Z(\mathcal Q)\subset\mathcal P$. For $a\in\mathcal P$ we have
$\mathbb E_{\mathcal Q}(a)\in\mathcal Z$. Hence for every $b\in\mathcal Q$,
$\tau(ab)=\tau(a\mathbb E_{\mathcal Z}(b))$, which yields
$\mathbb E_{\mathcal P}(b)=\mathbb E_{\mathcal Z}(b)$. We claim that for every
$z\in(\mathcal N)_1$ one can find $b_1,\ldots,b_m\in\mathcal Q$ and projections
$e_1,\ldots,e_m\in\mathcal Z$ satisfying the following relations
\begin{equation}\label{prod:ortho}
 b_i=e_i b_i,\quad \mathbb E_{\mathcal Z}(b_i b_j^*)=\delta_{ij}e_i,
 \quad \left\|z-\sum_{i=1}^m a_i b_i\right\|_2<\frac{\eta}{8},
 \qquad a_i=\mathbb E_{\mathcal P}(z b_i^*).
\end{equation}
Indeed, first pick  $x_i\in\mathcal P$, $y_i\in\mathcal Q$ with $1\leq i\leq m$, so that $\|z-\sum^m_{i=1} x_i y_i\|\leq \eta/16$.
By measurable diagonalization of the positive matrix
$(\mathbb E_{\mathcal Z}(y_i y_j^*))_{i,j}\in\mathbb M_m(\mathcal Z)$,
we may assume it is diagonal, with entries $h_i$. Here we multiply
the column of the $y_i$ by a unitary over $\mathcal Z$ and the
row of the $x_i$ by its adjoint. For $\delta>0$ let
$e_i=\mathbf1_{[\delta,\infty)}(h_i)$ and
$b_i=h_i^{-1/2}e_i y_i$, where the inverse is taken under $e_i$.
Then $\|(p-e_i)y_i\|_2^2=\tau((p-e_i)h_i)\leq\delta$.
Thus, for $\delta$ sufficiently small we have $\|z- \sum_i x_i h_i^{1/2} b_i\|_2\leq \eta/8$. Since the orthogonal projection
of $z$ onto $\oplus_i\overline{\mathcal P b_i}^{\,\|\cdot\|_2}$
is $\sum_i a_i b_i$, we obtain \eqref{prod:ortho}.
\smallskip 

Denote by $z_m=\sum_{i=1}^m a_i b_i$. Notice that in the case of
commuting factors we can simply take the $b_i$ to be the first
$m$ elements of an orthonormal basis of $L^2(\mathcal Q,\tau_p)$
contained in $\mathcal Q$, with $e_i=p$.

We next claim that
\begin{equation}\label{rowbounds}
 \sum_{i=1}^m a_i^*a_i
 \leq\mathbb E_{\mathcal P}(z^*z)\leq p
 \quad\text{and}\quad
 \sum_{i=1}^m a_ia_i^*
 \leq\mathbb E_{\mathcal P}(zz^*)\leq p.
\end{equation}

Indeed, letting $y=z-z_m$, by \eqref{prod:ortho},  we have $\mathbb E_{\mathcal P}(yb_i^*)=0$
for all $i$. Since $\mathbb E_{\mathcal Z}$
is tracial on $\mathcal Q$, we have
$\mathbb E_{\mathcal P}(b_i^*y)=\mathbb E_{\mathcal P}(y b_i^*)$,
as one sees first on products from $\mathcal P\mathcal Q$.
Thus, using $e_i a_i=a_i$ and \eqref{prod:ortho}, we obtain
\begin{align*}
 \mathbb E_{\mathcal P}(z^*z)
 &=\mathbb E_{\mathcal P}(z_m^*z_m)+\mathbb E_{\mathcal P}(y^*y)
   =\sum_{i=1}^m a_i^*a_i+\mathbb E_{\mathcal P}(y^*y),\\
 \mathbb E_{\mathcal P}(zz^*)
 &=\mathbb E_{\mathcal P}(z_mz_m^*)+\mathbb E_{\mathcal P}(yy^*)
   =\sum_{i=1}^m a_i a_i^*+\mathbb E_{\mathcal P}(yy^*).
\end{align*}

As $z$ is a contraction, these relations yield \eqref{rowbounds}.

We next use an averaging argument in $\mathcal Q$. Consider the closed convex hull
\[
 \mathcal K=\overline{\operatorname{co}}^{\|\cdot\|_2}
 \bigl\{(vb_ib_j^*v^*)_{1\leq i,j\leq m}
 \,\big|\,v\in\mathscr U(\mathcal Q)\bigr\}
 \subset\bigoplus_{i,j=1}^m L^2(\mathcal Q,\tau).
\]
Let $\xi=(\xi_{ij})_{i,j}\in\mathcal K$ be the unique element of minimal norm. Since $\mathcal K$ is invariant under simultaneous conjugation by the unitaries of $\mathcal Q$, the uniqueness of $\xi$ yields $v\xi_{ij}v^*=\xi_{ij}$ for all $v\in\mathscr U(\mathcal Q)$ and $1\leq i,j\leq m$. Moreover, each $\xi_{ij}\in \mathcal Q$ as it is a $\|\cdot\|_2$-limit of uniformly bounded elements of $\mathcal Q$; thus $\xi_{ij}\in\mathcal Z$. Since $\mathbb E_{\mathcal Z}$
is invariant under these conjugations, we have
$\xi_{ij}=\mathbb E_{\mathcal Z}(b_i b_j^*)=\delta_{ij}e_i$.

Thus, one can find $v_1,\ldots,v_r\in\mathscr U(\mathcal Q)$ and scalars $\theta_1,\ldots,\theta_r>0$ with $\sum_{\ell=1}^r\theta_\ell=1$ so that
\[
 \sum_{i,j=1}^m
 \left\|\sum_{\ell=1}^r\theta_\ell
 v_\ell b_ib_j^*v_\ell^*-\delta_{ij}e_i\right\|_2^2
 <\frac{\eta^2}{64}.
\]
Let $V\in {\mathbb M}_{m,r}(\mathcal Q)$ be the rectangular matrix with entries $V_{i\ell}=\sqrt{\theta_\ell}\,v_\ell b_i$.
Let $E=\operatorname{diag}(e_1,\ldots,e_m)$. By \eqref{prod:ortho},
$EV=V$. Since
$(VV^*)_{ij}=\sum_{\ell=1}^r\theta_\ell v_\ell b_ib_j^*v_\ell^*$,
the preceding inequality can be written as
\begin{equation}\label{gram}
 \|VV^*- E\|_2<\frac{\eta}{8}.
\end{equation}
\smallskip 

Next we will approximate $V$ in $\|\cdot\|_2$ by a matrix of Fourier polynomials whose operator norm is bounded independently of $m$ and $r$. To this end, let $V=BU$ be the polar decomposition of $V$, where $B=(VV^*)^{1/2}\in {\mathbb M}_m(\mathcal Q)$ and $U\in {\mathbb M}_{m,r}(\mathcal Q)$ is a partial isometry. Let $f:[0,\infty)\rightarrow[0,1]$ be given by $f(t)=\min\{t,1\}$ and let $V_0=f(B)U$. Clearly, $\|V_0\|_\infty\leq 1$. Moreover, since $UU^*$ is the support projection of $B$, using functional calculus in the corner with unit $E$ and \eqref{gram}, we obtain
\begin{align*}
 \|V-V_0\|_2
 &=\|(B-f(B))U\|_2=\|(B-E)_+\|_2\leq\|B^2-E\|_2=\|VV^*-E\|_2
 <\frac{\eta}{8}.
\end{align*}

Using Kaplansky's density theorem, for the weakly dense $C^*$-subalgebra ${\mathbb M_{m+r}}(\mathcal A\rtimes_{\sigma,r}G)$ of ${\mathbb M}_{m+r}(\mathcal M)$ and then passing to the corresponding rectangular corner, we can approximate $V_0$ in $\|\cdot\|_2$ by contractions in ${\mathbb M}_{m,r}(\mathcal A\rtimes_{\sigma,r}G)$. Approximating further in operator norm by matrices of Fourier polynomials, we can find $V_1\in {\mathbb M}_{m,r}(\mathcal M)$ whose entries are Fourier polynomials and such that
\begin{equation}\label{poly}
 \|V_1\|_\infty\leq 2,\qquad
 \|V_1-V_0\|_2<\frac{\eta}{8},
 \quad\text{and}\quad
 \|V_1-V\|_2<\frac{\eta}{4}.
\end{equation}
Let $F\subset G$ be the union of the Fourier supports of the entries of $V_1$. Clearly, $F$ is finite.

Fix $w,w'\in(\mathcal P)_1$ and let $R=(w a_i w')_{i=1}^m$
and $R^L=(\mathrm{P}_{S_L}(w a_i w'))_{i=1}^m$. Since $w,w'$
are contraction then relation \eqref{rowbounds} yields
\[
 \sum_i (w a_i w')^*(w a_i w')\leq (w')^*\Big(\sum_i a_i^*a_i\Big)w'\leq p,
 \qquad \sum_i (w a_i w')(w a_i w')^*\leq p.
\]
Thus $\|R\|_\infty\leq1$ and $\|R-R^L\|_2\leq\eta/8$ by
Lemma~\ref{rows}. Since $\mathcal P$ and $\mathcal Q$ commute,
$(RV)_\ell=\sqrt{\theta_\ell}\,v_\ell w z_m w'$.
By \eqref{rowops} and \eqref{poly},
\[
 \|RV-R^LV_1\|_2
 \leq\|R\|_\infty\|V-V_1\|_2+\|R-R^L\|_2\|V_1\|_\infty
 \leq\frac{\eta}{2}.
\]
Since the entries of $R^LV_1$ are supported on $S_LF$, we obtain
\[
 \left(\sum_{\ell=1}^r\theta_\ell
 \|(1-\mathrm{P}_{S_LF})(v_\ell w z w')\|_2^2\right)^{1/2}
 \leq\|z-z_m\|_2+\|RV-R^LV_1\|_2\leq\frac{5\eta}{8}.
\]
This proves \eqref{finiteavg}.\end{proof}

\begin{rem}
No estimate for the operator norm of $R^L$ enters the proof. This is why we replace $V$ by $V_1$ before truncating the row. Equally important, the size of $F$ and the number of averaging unitaries need not be bounded in terms of $\eta$. Only $L$ must be chosen uniformly in $z$.
\end{rem}

\section[Asymptotic vanishing of conditional expectations]{Asymptotic vanishing of conditional expectations}\label{escape}

In this section we prove Theorem~\ref{C} by combining the multiplicity estimates from Section~\ref{geometry} with the new averaging technique from Section~\ref{average}. It suffices to prove part \textup{(ii)}. Indeed, when $d=1$, we have 
$\mathcal A\rtimes_\sigma\widehat G_1=\mathcal A$. Thus, in the setting
of part \textup{(i)}, we clearly have $\mathcal P\nprec_{\mathcal M}\mathcal A$,
since  $\II$ factor $\mathcal P$ is $\II$ factor while $\mathcal A$ is abelian.

Let $G=G_1\times\cdots\times G_d$ and $\mathcal M=\mathcal A\rtimes_\sigma G$
be as in Theorem~\ref{C}\textup{(ii)}. For every $1\leq i\leq d$, let
$\mathcal M_{\widehat i}=\mathcal A\rtimes_\sigma\widehat G_i$. We will use both
the Fourier expansion over $\mathcal A$ and the one corresponding to
the decomposition $\mathcal M=\mathcal M_{\widehat i}\rtimes G_i$. For $x\in\mathcal M$
and $s\in G_i$ we denote by $x^{(i)}_s=\mathbb E_{\mathcal M_{\widehat i}}(xu_s^*)$
the corresponding Fourier coefficient. For $E\subset G_i$ let
$\mathrm{P}^i_E=\mathrm{P}_{\{h\in G\,|\,h_i\in E\}}$. Unless otherwise specified, by a Fourier polynomial we mean a
finite sum of the form $\sum_{s\in F}x_su_s$, where $F\subset G$
is finite and $x_s\in\mathcal A$. Similarly, by a Fourier
polynomial over $\mathcal M_{\widehat i}$ we mean a finite sum
of the form $\sum_{s\in F}x_su_s$, where $F\subset G_i$ is
finite and $x_s\in\mathcal M_{\widehat i}$.

With the notation of Section~\ref{spectral}, choose $q_i$ and
$(g_{i,j})_j$ as in Proposition~\ref{powers} whenever $G_i$ is
acylindrically hyperbolic. Otherwise, choose $q_i$ as in the
definition of $\NC$, made anti-symmetric, and $(g_{i,j})_j$
as in Proposition~\ref{one_sequence}. In either case we have
$|g_{i,j}|_i\to\infty$ and, for every $R>0$, one can find
$C_{i,R}\geq1$ and $j_{i,R}\in\mathbb N$ such that
\begin{equation}\label{prod:mult}
 \sup_{j\geq j_{i,R}}\sup_{h\in G_i}
 \#\{(s,t)\in S_{i,R}\times S_{i,R}\,|\,s g_{i,j}t=h\}
 \leq C_{i,R}.
\end{equation}
We will show that $g_j=(g_{1,j},\ldots,g_{d,j})$ satisfies
the conclusion of Theorem~\ref{C}\textup{(ii)}.
\smallskip

Let $\mathcal P,\mathcal Q\subset p\mathcal M p$ be as in the statement of the theorem.
Replacing $\mathcal P$ by $\mathcal Q'\cap p\mathcal M p$ preserves \eqref{prod:nonint}
by Popa's intertwining criterion. Moreover, it suffices to prove
\eqref{mainlimit} for the larger join. Thus, throughout the
proof we assume that $\mathcal P=\mathcal Q'\cap p\mathcal M p$ and let $\mathcal N=\mathcal P\vee\mathcal Q$.

\smallskip 
We record two estimates for products of Fourier truncations. The main point here is that, while the multiplicity bound $C$ enters the estimate of the $\|\cdot\|_2$-norm of such a product, the error incurred when pairing it with a contraction can be estimated independently of $C$. This will allow us to first choose the radius $R$ using the Fourier concentration estimates from Proposition~\ref{prod:gap} and subsequently adjust the accuracy of the averaging estimate in Lemma~\ref{finite} to account for the multiplicity bound $C$.

\begin{lem}\label{mult}

Let $\mathcal M=\mathcal B\rtimes_\alpha H$ be a tracial crossed
product. Let $S\subset H$ and $g\in H$ satisfy
\[
 \sup_{h\in H}\#\{(s,t)\in S\times S\,|\,sgt=h\}\leq C.
\]
Let $d=\sum_{s\in S}d_s u_s$ and $c=\sum_{t\in S}c_t u_t$ be
Fourier polynomials. If $\sum_t c_t c_t^*\leq1$, then
\begin{equation}\label{multineq}
 \|d u_g c\|_2^2\leq C\|d\|_2^2 .
\end{equation}
Independently of the hypotheses on the supports and coefficients,
for all $d,c,d_0,c_0\in L^2(\mathcal M)$ and
$\xi\in(\mathcal M)_1$ we have
\begin{equation}\label{scalar}
 |\tau(\xi^*(d u_g c-d_0u_g c_0))|
 \leq \|d\|_2\|c-c_0\|_2+\|d-d_0\|_2\|c_0\|_2 .
\end{equation}

\end{lem}

\begin{proof}
For every $h\in H$ the Fourier coefficient
$(du_gc)_h=\sum_{s,t\in S,\,sgt=h}d_s\alpha_{sg}(c_t)$
has at most $C$ terms. Thus by the Cauchy--Schwarz inequality,
\begin{align*}
 \|d u_g c\|_2^2
 &\leq C\sum_{h\in H}\sum_{\substack{s,t\in S\\ sgt=h}}
               \|d_s\alpha_{sg}(c_t)\|_2^2\\
 &= C\sum_{s\in S}\tau\left(d_s^*d_s\,\alpha_{sg}
              \left(\sum_{t\in S}c_t c_t^*\right)\right)
 \leq C\sum_{s\in S}\|d_s\|_2^2=C\|d\|_2^2 .
\end{align*}
For \eqref{scalar}, write the difference as
$d u_g(c-c_0)+(d-d_0)u_g c_0$ and apply the Cauchy--Schwarz
inequality to each term, using $\|\xi\|_\infty\leq1$.\end{proof}

\subsection{The choice of a coordinate}

By Proposition~\ref{prod:gap} we can choose a nonempty
$J\subset\{1,\ldots,d\}$ minimal with respect to inclusion among
those satisfying \eqref{prod:union}. Fix $i\in J$ and let
$I=J\setminus\{i\}$. We will use minimality to find elements of
$\mathcal P$ with a uniform amount of Fourier mass outside $W_{I,R}$
for arbitrarily large $R$. By \eqref{prod:nonint} we can also
arrange that their Fourier coefficients over $\mathcal M_{\widehat i}$
converge to zero.

We point out how the next two lemmas simplify when $J=\{i\}$,
in particular when $d=1$. By \eqref{prod:nonint} we can take
$w_n\in\mathscr U(\mathcal P)$ with
$\|\mathrm P^i_F(w_n)\|_2\to0$ for every finite $F\subset G_i$.
Then $T_n=1$ in Lemma~\ref{prod:select} and $a=b=p$ in
Lemma~\ref{prod:weights}. Indeed, $w_n^*w_n=p$ and the multipliers
$K_R$ defined below satisfy
$\sup_n\|K_R(w_n)-w_n\|_2\leq\beta_J(R)\to0$.
Thus in this case one can omit the proofs of both lemmas.

\begin{lem}\label{prod:select}
There exist $w_n\in(\mathcal P)_1$ and Fourier multipliers $T_n$ on
$L^2(\mathcal M)$ with scalar symbols $\varphi_n:G\to[0,1]$ such that
\begin{align}
 &\lim_{n\to\infty}\|\mathrm{P}^i_F(w_n)\|_2=0
       \quad\text{for every finite }F\subset G_i,\qquad
   \liminf_{n\to\infty}\|T_n(w_n)\|_2>0,\label{prod:spread}\\
 &\operatorname{supp}(\varphi_n)\subset
    \{s\in G\,|\,|s_k|_k>n\ \text{for every }k\in I\}.\label{prod:high}
\end{align}
Moreover, for every pair of Fourier polynomials $x,y\in\mathcal M$,
\begin{equation}\label{prod:comm}
 \lim_{n\to\infty}\left(\sup_{\|\zeta\|_2\leq1}
 \|T_n(x\zeta y)-xT_n(\zeta)y\|_2\right)=0 .
\end{equation}
\end{lem}

\begin{proof}
By \eqref{prod:nonint} and \cite{Po} there are unitaries
$u_m'\in\mathscr U(\mathcal P)$ satisfying $\|\mathrm{P}^i_F(u_m')\|_2\to0$ for every
finite $F\subset G_i$. If $I$ is empty, let $w_n=u_n'$ and $T_n=1$.
Otherwise, for $t\geq0$ let $\chi(t)=\min\{1,(t-1)_+\}$ and let
$T_n$ have symbol
\[
 \varphi_n(s)=\prod_{k\in I}\chi(|s_k|_k/n),\,\text{ for all }s\in G.
\]
From definition, clearly  \eqref{prod:high} holds. Since by \eqref{defect} for every fixed $h,g\in G$
the differences $|(hsg)_k|_k-|s_k|_k$ are bounded independently
of $s$, we obtain \eqref{prod:comm}.
By minimality of $J$, there are $\gamma>0$ and $x_n\in(\mathcal P)_1$
such that
\[
 \|T_n(x_n)\|_2\geq\|(1-\mathrm{P}_{W_{I,2n}})x_n\|_2\geq\gamma .
\]

Passing to a subsequence, we may assume that
$\mu(s)=\lim_n\|(x_n)^{(i)}_s\|_2^2$ exists for every $s\in G_i$.
We keep the corresponding subsequence of the $T_n$.
Since $\sum_{s\in G_i}\mu(s)\leq1$, we claim that for every
finite subset $F\subset G_i$ we have
\begin{equation}\label{prod:spreadclaim}
 \lim_{m\to\infty}\limsup_{n\to\infty}
 \|\mathrm{P}^i_F(u_m' x_n)\|_2=0.
\end{equation}
Indeed, given $\varepsilon>0$, choose a finite $H\subset G_i$ with
$\sum_{s\notin H}\mu(s)<\varepsilon^2$. Since the Fourier coefficients
of $x_n$ are contractions, we have
\[
 \|\mathrm{P}^i_F(u_m'\mathrm{P}^i_H(x_n))\|_2
 \leq\sum_{h\in H}\sum_{f\in F}\|(u_m')_{fh^{-1}}^{(i)}\|_2\to0
\]
as $m\to\infty$, uniformly in $n$. For each fixed $m$, pick a
Fourier polynomial $b$ over $\mathcal M_{\widehat i}$ with support
$K\subset G_i$, $\|b\|_\infty\leq2$ and
$\|u_m'-b\|_2<\varepsilon/(1+|H|)$. Since
$\|(1-\mathrm{P}^i_H)x_n\|_\infty\leq1+|H|$, we have
\[
 \|\mathrm{P}^i_F(u_m'(1-\mathrm{P}^i_H)x_n)\|_2
 \leq\varepsilon+2\|\mathrm{P}^i_{K^{-1}F\setminus H}(x_n)\|_2 .
\]
The limit superior of the right hand side as $n\to\infty$ is
at most $3\varepsilon$, which shows \eqref{prod:spreadclaim}.

On the other hand, for each fixed $m$ we have
\begin{equation}\label{prod:mass}
 \lim_{n\to\infty}\big(
 \langle T_n(u_m'x_n),u_m'x_n\rangle
 -\langle T_n(x_n),x_n\rangle\big)=0 .
\end{equation}
To see this, approximate $u_m'$ in $\|\cdot\|_2$ by a Fourier
polynomial $b$ over $\mathcal A$ with $\|b\|_\infty\leq2$. Replacing
$u_m'$ by $b$ in the first inner product incurs an error of at
most $3\|u_m'-b\|_2$. By \eqref{prod:comm}, the resulting inner
product differs from $\langle T_n(x_n),b^*b x_n\rangle$ by a
quantity tending to zero with $n$. Now use $p x_n=x_n$ and
$\|b^*b-p\|_2\leq3\|u_m'-b\|_2$ to obtain \eqref{prod:mass}.

Finally, $\langle T_n(x_n),x_n\rangle\geq\|T_n(x_n)\|_2^2
\geq\gamma^2$. Using \eqref{prod:spreadclaim} along an increasing
exhaustion of $G_i$ by finite sets, we can first choose $m_j$ and
then $n_j\geq j$ sufficiently large so that $w_j=u_{m_j}'x_{n_j}$
satisfies the first assertion of \eqref{prod:spread} and
$\langle T_{n_j}(w_j),w_j\rangle\geq\gamma^2/2$. Since $\|w_j\|_2\leq1$, the Cauchy--Schwarz inequality gives
$\|T_{n_j}(w_j)\|_2\geq\gamma^2/2$. Relabeling $T_{n_j}$
as $T_j$ and recalling that $n_j\geq j$, we obtain all the
desired conclusions.
\end{proof}

For $R\in\mathbb N$ let $K_R$ be the Fourier multiplier with
symbol $s\mapsto1-\chi(|s_i|_i/R)$, where
$\chi(t)=\min\{1,(t-1)_+\}$. Notice that $K_R$ only depends
on the $i$-th coordinate, equals the identity on the subspace
associated with $S_{i,R}$ and vanishes outside $S_{i,2R}$ in
this coordinate. As in \eqref{prod:comm}, $K_R$ asymptotically
commutes with left and right multiplication by Fourier polynomials
as $R\to\infty$. Moreover, by \eqref{prod:high}, for $n\geq R$, we have that 
\begin{equation}\label{prod:tail}
 \|(1-\mathrm{P}^i_{S_{i,R}})T_n(w_n)\|_2
 \leq\|(1-\mathrm{P}_{W_{J,R}})w_n\|_2\leq\beta_J(R).
\end{equation}

In the proof of Theorem~\ref{C}\textup{(ii)} we will use
$T_n(w_n)$ on the left and $K_R(w_m)^*$ on the right. The
following lemma allows us to recover a nonzero corner of the
original algebra after these truncations.

\begin{lem}\label{prod:weights}
Let $\omega$ be a free ultrafilter on $\mathbb N$ and denote by
\[
 a=\mathop{\mathrm{w}\!-\!\lim}_{n\to\omega}w_n^* T_n(w_n),
 \qquad
 b_R=\mathop{\mathrm{w}\!-\!\lim}_{m\to\omega}w_m^* K_R(w_m)
\]
the weak limits in $L^2(\mathcal M)$. Then $b_R\to b$ in $\|\cdot\|_2$
as $R\to\infty$, where $a,b\in\mathcal P$ and $0\ne a\leq b\leq p$.
\end{lem}

\begin{proof}
The weak limits exist since all the vectors are in the unit
ball of $L^2(\mathcal M)$. For $S\geq R$ we have $0\leq K_S-K_R\leq1$
as operators on $L^2(\mathcal M)$. Thus, by weak lower semicontinuity,
\[
 \|b_S-b_R\|_2^2
 \leq\lim_{m\to\omega}\|(K_S-K_R)(w_m)\|_2^2
 \leq\tau(b_S)-\tau(b_R).
\]
As $0\leq\tau(b_R)\leq1$, this proves the first assertion.

For $x,y\in\mathcal M$ we have
\begin{align}
 \tau(y^* a x)
 &=\lim_{n\to\omega}\langle T_n(w_n x),w_n y\rangle,\label{prod:forma}\\
 \tau(y^* b x)
 &=\lim_{R\to\infty}\lim_{m\to\omega}
    \langle K_R(w_m x),w_m y\rangle.\label{prod:formb}
\end{align}
Indeed, for Fourier polynomials these follow from \eqref{prod:comm}
and its analogue for $K_R$. For arbitrary $x,y\in\mathcal M$, approximate
them in $\|\cdot\|_2$ by uniformly bounded Fourier polynomials.
This is possible since the $w_n$ are contractions and $T_n,K_R$
are contractions on $L^2(\mathcal M)$. Taking $y=x$ we get
$0\leq\tau(x^* c x)\leq\|x\|_2^2$ for $c=a,b$. Hence $a,b\in \mathcal M$ are
positive contractions and since $pa=a, pb=b$ then $a,b\in p\mathcal M p$. Also, $\tau(a)\geq\lim_{n\to\omega}
\|T_n(w_n)\|_2^2>0$ by \eqref{prod:spread}.

Fix $u\in\mathscr U(\mathcal Q)$. Replacing $x,y$ by $ux,uy$ in
\eqref{prod:forma} gives
\[
 \tau(y^*u^*a u x)
 =\lim_{n\to\omega}\langle T_n(u w_n x),u w_n y\rangle
 =\lim_{n\to\omega}\langle T_n(w_n x),w_n y\rangle
 =\tau(y^*a x).
\]
For the second equality approximate $u$ by a uniformly bounded
Fourier polynomial $v$ in $\|\cdot\|_2$, use \eqref{prod:comm}
to move $v$ past $T_n$ and then approximate $p$ by $v^*v$,
as in \eqref{prod:mass}. The errors are uniform since
$\|w_n x\|_\infty\leq\|x\|_\infty$ and
$\|w_n y\|_\infty\leq\|y\|_\infty$. The same argument in
\eqref{prod:formb}, with the limit in $R$ taken last, gives
$u^* b u=b$. Thus $a,b\in\mathcal Q'\cap p\mathcal M p=\mathcal P$.

Finally, for a Fourier polynomial $x$, let $C_x\in\mathbb N$ be the bound
controlling the $i$-th length under right multiplication by
any element of its Fourier support. Using \eqref{prod:comm} and \eqref{prod:tail}, for $R>C_x$ we have
\[
 \lim_{n\to\omega}\|(1-\mathrm{P}^i_{S_{i,R}})T_n(w_n x)\|_2
 \leq \|x\|_\infty\beta_J(R-C_x).
\]
Since $T_n-K_R\leq(1-\mathrm{P}^i_{S_{i,R}})T_n$ pointwise on the
Fourier coefficients, we obtain
\[
 \tau(x^*a x)-\lim_{n\to\omega}\langle K_R(w_n x),w_n x\rangle
 \leq \|x\|_2\|x\|_\infty\beta_J(R-C_x).
\]
Letting $R\to\infty$ and using \eqref{prod:union} and
\eqref{prod:formb} yields $a\leq b$, as desired.
\end{proof}

\subsection{Vanishing of the conditional expectations}

\begin{proof}[Proof of Theorem~\ref{C}]
With the notation of Lemmas~\ref{prod:select} and~\ref{prod:weights},
we first show that for every $x,y\in\mathcal M$ we have
\begin{equation}\label{prod:weighted}
 \lim_{j\to\infty}\left(\sup_{z\in(\mathcal N)_1}
 \big|\tau(z^* a x u_{g_j} y b)\big|\right)=0.
\end{equation}
Let first $x=a_1u_{h_1}$
and $y=a_2u_{h_2}$ for $a_1,a_2\in(\mathcal A)_1$ and $h_1,h_2\in G$.

\smallskip

Fix $\varepsilon>0$ and choose $R\in\mathbb N$ sufficiently large so that
$\beta_J(R)<\varepsilon$ and $\|b_R-b\|_2<\varepsilon$. By \eqref{prod:high}
and \eqref{prod:tail}, taking finite Fourier truncations of
$\mathrm{P}^i_{S_{i,R}}T_n(w_n)$, we can find Fourier polynomials $A_n$
supported on
\[
 \{s\in G\,|\,|s_i|_i\leq R,\ \ |s_k|_k>n
                         \text{ for every }k\in I\}
\]
such that $\|A_n\|_2\leq1$ and
$\limsup_n\|A_n-T_n(w_n)\|_2\leq\varepsilon$. Let
$d_n=A_n x$ and $\widetilde c_m=y K_R(w_m)^*$. For
$\rho=2R+\max\{|(h_1)_i|_i,|(h_2)_i|_i\}+D_i$ their Fourier
supports in the $i$-th coordinate lie in $S_{i,\rho}$.
Also, for every $k\in I$ the $k$-th lengths of the elements in
the Fourier support of $d_n$ tend uniformly to infinity with $n$.

The Fourier coefficients of $\widetilde c_m$ over $\mathcal M_{\widehat i}$ are
scalar multiples, of modulus at most one, of those of $y w_m^*$,
since $K_R$ depends only on the $i$-th coordinate and $y$ is a
monomial. Consequently,
\begin{equation}\label{prod:row}
 \sum_{t\in G_i}(\widetilde c_m)^{(i)}_t((\widetilde c_m)^{(i)}_t)^*
 \leq\mathbb E_{\mathcal M_{\widehat i}}(y w_m^*w_m y^*)\leq1.
\end{equation}
Here we used that for $c\in\mathcal M$ we have
$\sum_t c_t^{(i)}(c_t^{(i)})^*=\mathbb E_{\mathcal M_{\widehat i}}(cc^*)$
in $L^1(\mathcal M_{\widehat i})$, as follows by approximating
$c$ in $\|\cdot\|_2$ by its finite Fourier truncations.
This is the reason for using different truncations on the two
sides. Truncating also in the remaining coordinates on the right
would affect the Fourier expansions of the individual coefficients
in $\mathcal M_{\widehat i}$.

For later use we approximate $\widetilde c_m$ in $\|\cdot\|_2$ within
$1/m$ by a Fourier polynomial $c_m$ over $\mathcal A$ whose $i$-th support
is contained in $S_{i,\rho}$ and whose coefficients
$c_{m,t}=(c_m)_t^{(i)}$ still satisfy $\sum_t c_{m,t}c_{m,t}^*\leq1$.
Indeed, first retain finitely many $i$-th coefficients of $\widetilde c_m$.
By \eqref{prod:row} the resulting row is a contraction. Applying
Kaplansky's density theorem to this row over $\mathcal M_{\widehat i}$,
as in the proof of \eqref{poly}, we can approximate it in
$\|\cdot\|_2$ by a row of Fourier polynomials over $\mathcal A$, rescaling
the row to be contractive. Finally, \eqref{prod:spread} gives that 
\begin{equation}\label{prod:point}
 \lim_{n\to\infty}\|(d_n)_s^{(i)}\|_2
 =\lim_{m\to\infty}\|c_{m,s}\|_2=0,\,\text{ for all } \,s\in G_i.
\end{equation}
Indeed, the truncations defining $A_n$ and $K_R(w_m)$ decrease
the $2$-norm of each $i$-th coefficient, and multiplication by a
fixed monomial only shifts the indices and multiplies the
coefficients by contractions, up to the action.

\smallskip

Let $C=C_{i,\rho}$ be given by \eqref{prod:mult}. We now claim that for all $n,m\in\mathbb N$ and  $j\geq j_{i,\rho}$ we have 
\begin{equation}\label{prod:norm}
 \|d_n u_{g_j} c_m\|_2\leq\sqrt C.
 .\end{equation}
To see this, let $g_j=\widehat g_j g_{i,j}$ with
$\widehat g_j\in\widehat G_i$. Then $d_n u_{\widehat g_j}$ has
the same $i$-th Fourier support as $d_n$ and has $2$-norm at most
one. Applying Lemma~\ref{mult} to $d_n u_{\widehat g_j}$ and $c_m$
in $\mathcal M=\mathcal M_{\widehat i}\rtimes G_i$, with
$S=S_{i,\rho}$, gives \eqref{prod:norm}.
Notice that the same estimate holds if we omit any subset of the
$i$-th coefficients of $c_m$.

\smallskip

Let $\eta=\varepsilon/\sqrt C$. Apply Lemma~\ref{finite} to
the family $S_L=W_{J,L}$ to obtain $L$. This is possible by
\eqref{prod:union}, since $\mathscr Z(\mathcal Q)\subset\mathcal P$.
Fix $j\geq j_{i,\rho}$ sufficiently large so that
$|g_{i,j}|_i>L+2\rho+4D_i$ and let $g=g_j$.
For an arbitrary $z\in(\mathcal N)_1$, let $F$, $v_\ell$ and
$\theta_\ell$ be given by \eqref{finiteavg}. These choices
will stay fixed as $n$ and $m$ vary. Now consider the following elements
\[
 Y_{n,m}=d_n u_g c_m,\qquad
 \xi_{\ell,n,m}=v_\ell w_n z w_m^* .
\]
Notice that $\xi_{\ell,n,m}$ are contractions. We show that
\begin{equation}\label{prod:estimate}
 \limsup_{m\to\infty}\limsup_{n\to\infty}
 \left|\sum_{\ell=1}^r\theta_\ell
       \langle v_\ell Y_{n,m},\xi_{\ell,n,m}\rangle\right|
 \leq 3\varepsilon .
\end{equation}

\smallskip
\noindent\emph{Asymptotic orthogonality.}
For every $\ell$ choose a Fourier polynomial $v_\ell^0$ with
$\|v_\ell^0\|_\infty\leq2$ and $\|v_\ell^0-v_\ell\|_2<\varepsilon/\sqrt C$.
By \eqref{prod:norm},
\[
 |\langle(v_\ell-v_\ell^0)Y_{n,m},\xi_{\ell,n,m}\rangle|
 \leq\|v_\ell-v_\ell^0\|_2\|Y_{n,m}\|_2<\varepsilon .
\]
For each $h$ in the union of the Fourier supports of the $v_\ell^0$
and each $f\in F$, apply Lemma~\ref{overlap} in $G_i$.
Thus one can find a finite set $H\subset G_i$ such that for every
$t\in S_{i,\rho}\setminus H$ there are only finitely many
$s\in S_{i,\rho}$ satisfying
\begin{equation}\label{prod:relation}
 h_i s g_{i,j}t\in S_{i,L} f_i
\end{equation}
for some such $h,f$. Here it is essential that the lower bound
on $|g_{i,j}|_i$ is independent of $h$ and $f$.

Let $c_m^\circ=(1-\mathrm{P}^i_H)c_m$ and
$Y_{n,m}^\circ=d_n u_g c_m^\circ$. By \eqref{prod:norm} and the
observation following its proof, $\|Y_{n,m}^\circ\|_2\leq\sqrt C$.
Moreover, by \eqref{prod:point}, uniformly in $n$, we have
\[
 |\langle v_\ell^0(Y_{n,m}-Y_{n,m}^\circ),\xi_{\ell,n,m}\rangle|
 \leq2\|d_n\|_2\|\mathrm{P}^i_H(c_m)\|_2\to0\quad\text{as }m\to\infty .
\]
Here we estimated the contribution of the exceptional coefficients
directly in the scalar product, as in \eqref{scalar}.

We claim that for every fixed $m$ and $1\leq\ell\leq r$ we have
\begin{equation}\label{prod:vanish}
 \lim_{n\to\infty}
 \|\mathrm{P}_{W_{J,L}F}(v_\ell^0Y_{n,m}^\circ)\|_2=0.
\end{equation}
Indeed, for $k\in I$ and $f\in F$ the $k$-th lengths of the
elements in the Fourier support of $v_\ell^0 d_n u_g c_m^\circ u_f^*$
tend uniformly to infinity with $n$, by \eqref{defect} and the
finiteness of the supports of $v_\ell^0$ and $c_m^\circ$.
For the $i$-th coordinate, the Fourier support of $c_m^\circ$ in
$G_i$ is a fixed finite subset of $S_{i,\rho}\setminus H$. Thus
only finitely many $s$ occur in \eqref{prod:relation}. Denoting
their set by $E_m$, the contribution from this coordinate is
bounded in $2$-norm by
$2\|\mathrm{P}^i_{E_m}(d_n)\|_2\|c_m^\circ\|_\infty$, which tends to
zero by \eqref{prod:point}. This proves \eqref{prod:vanish}.

Let $T=1-\mathrm{P}_{W_{J,L}F}$. By \eqref{prod:vanish}, for fixed
$m$ we may replace $\xi_{\ell,n,m}$ by $T\xi_{\ell,n,m}$ in the
scalar products with $v_\ell^0Y_{n,m}^\circ$, up to an error
tending to zero with $n$. By Cauchy--Schwarz and
\eqref{finiteavg} applied to $w=w_n$ and $w'=w_m^*$,
\[
 \left|\sum_{\ell=1}^r\theta_\ell
    \langle v_\ell^0 Y_{n,m}^\circ,T\xi_{\ell,n,m}\rangle\right|
 \leq 2\sqrt C\left(\sum_{\ell=1}^r\theta_\ell
           \|T\xi_{\ell,n,m}\|_2^2\right)^{1/2}
 \leq 2\sqrt C\,\eta=2\varepsilon .
\]
Letting first $n$ and then $m$ tend to infinity and using the two
preceding error estimates gives \eqref{prod:estimate}.

\smallskip

Let $X=x u_g y$. Since $\xi_{\ell,n,m}$ and $v_\ell$ are
contractions, applying \eqref{scalar} with $d_0=T_n(w_n)x$,
$c_0=\widetilde c_m$ and $\xi=v_\ell^*\xi_{\ell,n,m}$ gives
\begin{align*}
 &\left|\langle v_\ell Y_{n,m},\xi_{\ell,n,m}\rangle
 -\tau\big(\xi_{\ell,n,m}^*v_\ell T_n(w_n) X K_R(w_m)^*\big)\right|\\
 &\hspace{12mm}\leq \|d_n\|_2\|c_m-\widetilde c_m\|_2
      +\|A_n-T_n(w_n)\|_2\|K_R(w_m)\|_2
 \leq 1/m+\|A_n-T_n(w_n)\|_2 .
\end{align*}
The trace in the preceding inequality is well defined since
$L^2(\mathcal M)L^2(\mathcal M)\subset L^1(\mathcal M)$. Using $v_\ell^*v_\ell=p$ and
$w_n^*p=w_n^*$, it equals
\[
 \tau\big(z^*w_n^*T_n(w_n)\,X\,K_R(w_m)^*w_m\big),
\]
independently of $\ell$. By Lemma~\ref{prod:weights}, its limit
along $\omega$, first in $n$ and then in $m$, is
$\tau(z^*a X b_R^*)$. Thus \eqref{prod:estimate} and our choice of
$A_n$ give $|\tau(z^*a X b_R^*)|\leq4\varepsilon$. Since
$\|b_R-b\|_2<\varepsilon$ and $b=b^*$, we obtain
\[
 |\tau(z^*a x u_{g_j} y b)|\leq5\varepsilon .
\]
The lower bound on $j$ is independent of $z$. This proves
\eqref{prod:weighted} for monomials and hence for Fourier
polynomials. For arbitrary $x,y\in\mathcal M$ and Fourier
polynomials $x_0,y_0$, the error in replacing $x,y$ by $x_0,y_0$
is bounded, uniformly in $j$ and $z\in(\mathcal N)_1$, by
$\|x-x_0\|_2\|y\|_\infty+\|x_0\|_\infty\|y-y_0\|_2$.
Approximating first $x$ and then $y$ gives \eqref{prod:weighted}.
By duality, \eqref{prod:weighted} gives
$\|\mathbb E_{\mathcal N}(a x u_{g_j} y b)\|_1\to0$. Since these conditional
expectations are uniformly bounded in operator norm, we have
$\|\mathbb E_{\mathcal N}(a x u_{g_j} y b)\|_2\to0$ as well.
Let $e$ be the central support of $a$ in $\mathcal P$. Then
$0\ne e\in\mathscr Z(\mathcal P)\subset\mathscr Z(\mathcal N)$ and, since $a\leq b$, $e$
is dominated by the central support of $b$ in $\mathcal P$. Hence $e$
can be approximated in $\|\cdot\|_2$ both by finite sums of
elements of $\mathcal P a\mathcal P$ and by finite sums of elements of
$\mathcal P b\mathcal P$. By $\mathcal N$-bimodularity and successive approximation
on the left and on the right it follows that
\begin{equation}\label{prod:summand}
 \lim_{j\to\infty}\|\mathbb E_{\mathcal N}(e x u_{g_j}y e)\|_2=0
 \qquad\text{for all }x,y\in\mathcal M.
\end{equation}

Finally, if $0\ne e_0\in\mathscr Z(\mathcal P)$ is a projection, then
$(\mathcal Q e_0)'\cap e_0\mathcal M e_0=\mathcal P e_0$ and $\mathcal Q e_0$ has no amenable
direct summand. Also \eqref{prod:nonint} passes to $\mathcal P e_0$
by compressing the unitaries in Popa's criterion. Thus the same
argument gives a nonzero central projection $e\leq e_0$ satisfying
\eqref{prod:summand}, with the same sequence $(g_j)_j$. A maximal
family of mutually orthogonal such projections sums to $p$.
Since they are central in $\mathcal N$, \eqref{prod:summand} holds for
every finite partial sum. If $f$ is such a sum, the remaining
term is bounded in $2$-norm by
$\|x\|_\infty\|y\|_\infty\tau(p-f)^{1/2}$. This proves
\eqref{mainlimit}.
\end{proof}

\subsection{Commuting subalgebras with amenable direct summands}

We finish this section by recording a consequence for arbitrary
commuting subalgebras. In this case the sequence may depend on
the pair of subalgebras.

\begin{prop}\label{prod:mixed}
Let $G$ and $\mathcal M$ be as in Theorem~\ref{C}\textup{(ii)} and let
$\mathcal P,\mathcal Q\subset p\mathcal M p$ be commuting von Neumann subalgebras.
Assume that for every $1\leq i\leq d$ we have
\[
 \mathcal P\nprec_{\mathcal M}\mathcal M_{\widehat i}
 \qquad\text{and}\qquad \mathcal Q\nprec_{\mathcal M}\mathcal M_{\widehat i}.
\]
Then there is a sequence $(k_j)_j\subset G$ such that for
every $x,y\in\mathcal M$,
\[
 \lim_{j\to\infty}\|\mathbb E_{\mathcal P\vee\mathcal Q}(p x u_{k_j} y p)\|_2=0.
\]
In particular, $\mathrm L(G)\nprec_{\mathcal M}\mathcal P\vee\mathcal Q$.
If $\mathcal P\vee\mathcal Q$ has no amenable direct summand, we may take
the sequence from Theorem~\ref{C}\textup{(ii)}.
\end{prop}

\begin{proof}
Let $\mathcal N=\mathcal P\vee\mathcal Q$ and let
$e_{\mathcal P}\in\mathscr Z(\mathcal P)$ and
$e_{\mathcal Q}\in\mathscr Z(\mathcal Q)$ be the units of the
maximal amenable direct summands of $\mathcal P$ and $\mathcal Q$,
respectively. Clearly, both projections belong to
$\mathscr Z(\mathcal N)$. Let $e=e_{\mathcal P}e_{\mathcal Q}$.
Notice that $\mathcal N e$ is amenable, being generated by two
commuting amenable von Neumann algebras.

Applying Theorem~\ref{C}\textup{(ii)} on $p-e_{\mathcal Q}$ and,
after interchanging $\mathcal P$ and $\mathcal Q$, on
$e_{\mathcal Q}(p-e_{\mathcal P})$, whenever these projections
are nonzero, we obtain
\[
 \lim_{j\to\infty}
 \|\mathbb E_{\mathcal N}((p-e)x u_{g_j}y(p-e))\|_2=0
 \quad\text{for every }x,y\in\mathcal M.
\]
In particular, if $\mathcal N$ has no amenable direct summand,
then $e=0$, proving the last assertion.

The above limit implies that
$\mathrm L(G)\nprec_{\mathcal M}\mathcal N(p-e)$.
Moreover, since $\mathrm L(G)$ has no amenable direct summand
by Lemma~\ref{center} applied to each $G_i$, we also have
$\mathrm L(G)\nprec_{\mathcal M}\mathcal N e$.
Consequently, $\mathrm L(G)\nprec_{\mathcal M}\mathcal N$.
Applying Popa's intertwining criterion \cite{Po} (see \cite[Theorem~2.1]{DHI})  to the generating
subgroup $\{u_g\,|\,g\in G\}$ of $\mathrm L(G)$ gives the
desired sequence $(k_j)_j\subset G$.
\end{proof}

\begin{rem}
The assertion concerning powers in Theorem~\ref{C}\textup{(ii)}
need not persist in the presence of a common amenable summand.
For instance, let $G_i=(H_i\times K_i)*\mathbb Z$, with
$H_i=K_i=\mathbb F_2$ for $i=1,2$. These groups are exact and
acylindrically hyperbolic. For the trivial action of
$G=G_1\times G_2$ on $\mathbb C^2$ with equal weights and any
$a=(a_1,a_2)$ with both $a_i$ of infinite order, let
\[
 \mathcal P=\mathrm L(H_1\times H_2)\oplus\mathrm L(\langle a\rangle),
 \qquad
 \mathcal Q=\mathrm L(K_1\times K_2)\oplus\mathrm L(\langle a\rangle).
\]
The algebras commute and satisfy both non-intertwining assumptions
of Proposition~\ref{prod:mixed}, as is seen by taking on each
summand group elements tending to infinity in both coordinates.
However, $\|\mathbb E_{\mathcal P\vee\mathcal Q}(u_{a^j})\|_2\geq1/\sqrt2$ for all $j$.
\end{rem}

\section[Proofs of Theorem~\ref{A} and Corollary~\ref{B}]{Proofs of Theorem~\ref{A} and Corollary~\ref{B}}\label{index}

\begin{lem}\label{center}
Let $G\in\NC$. Then $\mathrm L(G)$ is a finite direct sum of
non-McDuff $\mathrm{II}_1$ factors. Moreover, for every free ergodic
probability measure preserving action $\sigma:G\curvearrowright(X,\mu)$,
the factor $L^\infty(X,\mu)\rtimes_\sigma G$ is non-McDuff.
\end{lem}

\begin{proof}
By \cite[Corollary~7.2]{CKP}, $G$ has only finitely many finite
conjugacy classes. Thus $\mathscr Z(\mathrm L(G))$ is finite dimensional.
Moreover, $\mathrm L(G)$ is diffuse since $G$ is infinite.

Let $\mathcal A=\mathbb C$ or $\mathcal A=L^\infty(X,\mu)$ as above,
let $\mathcal M=\mathcal A\rtimes_\sigma G$ and let $\omega$ be a free ultrafilter on $\mathbb N$. Since $G$ is
nonamenable, every weakly-$\ell^2$ representation of $G$ is
nonamenable by Fell's absorption principle. Thus $G$ satisfies
condition $\mathcal{NC}$ of \cite[Notation~0.1]{CSU}. Applying
\cite[Theorem~A]{CSU} to the family consisting of the trivial subgroup,
we obtain $\mathcal M'\cap\mathcal M^\omega\subset
\mathcal A^\omega\vee\mathcal M=\mathcal A^\omega\rtimes G$.
For $\mathcal A=\mathbb C$ this gives
$\mathrm L(G)'\cap\mathrm L(G)^\omega=\mathscr Z(\mathrm L(G))$.

For a free ergodic action we have
$\mathcal A'\cap(\mathcal A^\omega\rtimes G)=\mathcal A^\omega$.
Indeed, if $x=\sum_{s\in G}x_su_s$ commutes with $\mathcal A$, then
$(a-\sigma_s(a))x_s=0$ for every $a\in\mathcal A$. For $s\neq e$,
the supports of these differences have supremum $1$ by freeness, so
$x_s=0$. Thus in both cases $\mathcal M'\cap\mathcal M^\omega$ is
abelian, which proves the assertion.
\end{proof}

\begin{proof}[Proof of Theorem~\ref{A}]
Suppose, towards a contradiction, that $\mathcal B,\mathcal C\subset p\mathcal M p$
are commuting diffuse subalgebras so that
$\mathcal N=\mathcal B\vee\mathcal C\subset p\mathcal M p$ has finite
Pimsner--Popa index. Since $\mathscr Z(p\mathcal M p)$ is finite dimensional
by Lemma~\ref{center}, so is $\mathcal N'\cap p\mathcal M p$ by
\cite[Corollary~4.3]{FK}. Let $r$ be a minimal projection in this
relative commutant. Then $(\mathcal N r)'\cap r\mathcal M r=\mathbb C r$,
so both $\mathcal N r$ and $r\mathcal M r$ are factors.

The inclusion $\mathcal N r\subset r\mathcal M r$ still has finite
index. Indeed, for every $x\in(r\mathcal M r)_+$ and $y\in\mathcal N_+$
we have
\[
 \tau(\mathbb E_{\mathcal N r}(x)yr)
 =\tau(xy)=\tau(\mathbb E_{\mathcal N}(x)y)
 \geq\tau(\mathbb E_{\mathcal N}(x)yr).
\]
Hence $\mathbb E_{\mathcal N r}(x)\geq\mathbb E_{\mathcal N}(x)r
\geq\kappa x$ for some $\kappa>0$ independent of $x$.

Since $\mathcal B r$ and $\mathcal C r$ commute and generate the factor
$\mathcal N r$, they are factors. They are diffuse as normal images of
diffuse algebras. Thus $\mathcal N r=\mathcal B r\bar\otimes\mathcal C r$.
If either factor were amenable, it would be hyperfinite by \cite{Co}.
Hence $\mathcal N r$ would be McDuff and so would $r\mathcal M r$ by
\cite[Theorem~2.2 and Proposition~1.11(ii)]{PP}. This contradicts
Lemma~\ref{center} since $r\mathcal M r$ is a corner of a single factor
summand of $\mathcal M$ and being McDuff is invariant under amplification.

Thus both $\mathcal B r$ and $\mathcal C r$ are nonamenable. By
Theorem~\ref{C}\rev{\textup{(i)}} and Popa's intertwining criterion \cite{Po}, we obtain
$\mathcal M\nprec_{\mathcal M}\mathcal N r$. This contradicts
\cite[Lemma~2.3(2)]{CKP}, since finite index gives
$r\mathcal M r\prec_{\mathcal M}\mathcal N r$ and hence
$\mathcal M\prec_{\mathcal M}\mathcal N r$.
\end{proof}

\begin{proof}[Proof of Corollary~\ref{B}]
By Proposition~\ref{powers}, every acylindrically hyperbolic
group belongs to the class $\NC$. Moreover, since $G$ is exact
and $\mathcal A$ is abelian, the reduced crossed product
$\mathcal A\rtimes_{\sigma,r}G$ is exact and hence locally
reflexive \cite{BO}. Thus both assertions follow immediately
from Theorem~\ref{A}.
\end{proof}

\section{Unique prime factorization}\label{upf}

\begin{proof}[Proof of Theorem~\ref{D}]
Let $\mathcal M_i=\mathrm L(G_i)$ and
$\mathcal M_{\widehat i}=\bar\otimes_{k\ne i}\mathcal M_k$.
We proceed by induction on $d$. The case $d=1$ follows from
Theorem~\ref{A} and the assertion is immediate when $m=1$.
Thus we may assume $d,m\geq2$. Note that the induction
hypothesis also applies to an amplification by $t>0$ of a
product of $d-1$ factors, with the product of the resulting
scalars equal to $t$. 

Since $\mathcal M$ is nonamenable, after reordering we may assume that
$\mathcal N_1$ is nonamenable. Let
$\mathcal R=\mathcal N_2\bar\otimes\cdots\bar\otimes\mathcal N_m$.
First we argue that for some $1\leq i\leq d$ we have
\begin{equation}\label{prod:force}
 \mathcal R\prec_{\mathcal M}\mathcal M_{\widehat i}.
\end{equation}
Indeed, otherwise applying Theorem~\ref{C}\textup{(ii)} to
$\mathcal P=\mathcal R$ and $\mathcal Q=\mathcal N_1$ yields a sequence $(g_j)_j\subset G$
so that
$1=\|u_{g_j}\|_2
 =\|\mathbb E_{\mathcal R\vee\mathcal N_1}(u_{g_j})\|_2\to0,$ which is a 
contradiction.

Since $\mathcal R'\cap\mathcal M=\mathcal N_1$ is a factor, by \eqref{prod:force}
and \cite[Proposition~12 and its proof]{OP} we can find $t>0$
such that, after conjugating by a unitary in $\mathcal M$ and writing
$\mathcal M=\mathcal M_{\widehat i}^{\,t}\bar\otimes\mathcal M_i^{\,1/t}$, we have
$\mathcal R\subset\mathcal M_{\widehat i}^{\,t}$. Indeed, \eqref{prod:force}
gives precisely the nonzero $\mathcal R$--$\mathcal M_{\widehat i}$
subbimodule of $L^2(\mathcal M)$ of finite right dimension used in that
proof. Let $\mathcal K=\mathcal R'\cap\mathcal M_{\widehat i}^{\,t}$.
Taking relative commutants gives
\[
 \mathcal N_1=\mathcal K\bar\otimes\mathcal M_i^{\,1/t}.
\]
In particular $\mathcal K$ is a  factor. Since
$\mathcal R\vee\mathcal N_1=\mathcal M$, applying the conditional expectation
onto $\mathcal M_{\widehat i}^{\,t}$ gives
\[
 \mathcal M_{\widehat i}^{\,t}
 =\mathcal N_2\bar\otimes\cdots\bar\otimes\mathcal N_m\bar\otimes\mathcal K.
\]

If $\mathcal K$ is diffuse, apply the induction hypothesis to
this decomposition. Let $J_2,\ldots,J_m,J_0$ be the resulting
blocks of $\{1,\ldots,d\}\setminus\{i\}$ and let
$t_2,\ldots,t_m,t_0$ be the corresponding scalars, with
$t_2\cdots t_m t_0=t$. Since
$\mathcal N_1=\mathcal K\bar\otimes\mathcal M_i^{\,1/t}$, we get the conclusion by letting
$J_1=J_0\cup\{i\}$ and $t_1=t_0/t$.

If $\mathcal K\cong\mathbb M_s(\mathbb C)$, apply the induction
hypothesis to the decomposition with factors
$\mathcal N_2\bar\otimes\mathcal K,\mathcal N_3,\ldots,\mathcal N_m$. Denote the
corresponding scalars by $t_2',t_3,\ldots,t_m$, so that
$t_2't_3\cdots t_m=t$. Moving the matrix algebra back to the
first tensor factor, we obtain $J_1=\{i\}$, $t_1=s/t$ and
$t_2=t_2'/s$.  In both cases the conjugating unitary supplied
by induction belongs to $\mathcal M_{\widehat i}^{\,t}$ and commutes
with $\mathcal M_i^{\,1/t}$. This proves the simultaneous conjugacy
and the equality $t_1\cdots t_m=1$, as desired.
\end{proof}

\end{document}